  \documentclass[10pt,twoside]{article}
  \usepackage[paperwidth=174mm,paperheight=246mm,textwidth=31pc,textheight=197mm,centering,headheight=13pt,headsep=12pt]{geometry}
  \usepackage{fancyhdr,caption,titlesec}
  \usepackage[numbers,sort&compress]{natbib}
  \usepackage{hyperref}
  \titleformat{\section}{\large\bfseries}{\thesection.}{.5em}{}
  \titleformat{\subsection}[runin]{\normalsize\itshape}{\thesubsection.}{.5em}{}[.\enspace]
  \titlespacing*{\subsection}{0pt}{2.4ex plus .3ex minus .3ex}{0pt}
\usepackage[T1]{fontenc}
\usepackage{newtxtext}
\usepackage{mathtools,amsthm}
\usepackage{newtxmath}
\usepackage{booktabs,microtype,graphicx,xcolor,array,needspace}
\definecolor{linkink}{HTML}{15596A}
\hypersetup{pdftitle={A First-Order Transition in the Three-Dimensional Potts Model for q >= 19},pdfauthor={Zhongpu Qiu},colorlinks=true,linkcolor=linkink,citecolor=linkink,urlcolor=linkink,bookmarksnumbered=true}
\newtheorem{theorem}{Theorem}[section]
\newtheorem{lemma}[theorem]{Lemma}
\newtheorem{prop}[theorem]{Proposition}
\newtheorem{cor}[theorem]{Corollary}
\theoremstyle{definition}
\theoremstyle{remark}\theoremstyle{plain}
\numberwithin{equation}{section}
\newcommand{\Z}{\mathbb Z}\newcommand{\R}{\mathbb R}
\newcommand{\E}{\mathbb E}
\newcommand{\ind}{\mathbf 1}\newcommand{\B}{\mathcal B}
\newcommand{\cH}{\mathcal H}\newcommand{\cE}{\mathcal E}
\newcommand{\cF}{\mathcal F}\newcommand{\cP}{\mathcal P}
\newcommand{\e}{\mathrm e}\newcommand{\dd}{\mathrm d}
\newcommand{\wt}{\widetilde}\newcommand{\eps}{\varepsilon}
\newcommand{\conn}{\longleftrightarrow}

\newcommand{\phif}{\phi^0_{p,q}}\newcommand{\phiw}{\phi^1_{p,q}}
\newcommand{\sect}[1]{Sect.~\ref{#1}}
\newcommand{\lead}[1]{\par\smallskip\noindent\textit{#1.}\enspace}
\newcommand{\file}[1]{\texttt{#1}}
\newcommand{\pTitle}{A First-Order Transition in the Three-Dimensional Potts Model for \texorpdfstring{$q\geq 19$}{q >= 19}}
\newcommand{\pAbstract}{Consider the nearest-neighbour ferromagnetic Potts model on the simple cubic lattice at zero field. We give a computer-assisted proof of a first-order transition for every integer $q\geq19$. At criticality the free random-cluster measure has exponentially decaying connections, whereas in the wired measure the origin belongs to an infinite cluster with probability greater than $0.031$. The derivative of the pressure per site jumps by more than $6.6\times10^{-8}$ when each satisfied bond has energy $-1$. The random-cluster statements hold for real $q\geq19$. We compare the probability of each interface in the physical model with the probability of recovering that same interface in an auxiliary Ising experiment. The experiment can recover at most one interface through a given edge. This allows us to sum over shapes without using a worst-case probability for each area. The final comparison reduces to inequalities on 25 sites.}
\AtBeginDocument{\raggedbottom\clubpenalty=6000\widowpenalty=6000\displaywidowpenalty=6000}
\begin{document}
\thispagestyle{empty}
\noindent{\small\itshape Mathematical Physics\hfill Preprint}\par\vspace{19pt}
{\raggedright\fontsize{17}{20}\selectfont\bfseries\pTitle\par}
\vspace{11pt}\noindent{\large\bfseries Zhongpu Qiu}\par\vspace{4pt}
{\small\noindent Beijing Normal University, Beijing, China, and\\Shanghai Artificial Intelligence Laboratory, Shanghai, China\\E-mail: \href{mailto:slszqzp@outlook.com}{slszqzp@outlook.com}\par}
\vspace{17pt}\noindent\textbf{Abstract.}\enspace\pAbstract\par

\section{Introduction}\label{intro}

Take a large cube and look at a spin near its centre. In one experiment leave the boundary free. In a second experiment fix every boundary spin to colour~1. At high temperature the spin in the centre eventually forgets which experiment we performed. At low temperature it does not. What happens at the temperature separating these two regimes?

On the simple cubic lattice we prove that, for $q\ge19$, two things happen at once. With a free boundary, correlations decay exponentially fast even at the transition. With a fixed boundary, a bias towards colour~1 persists at arbitrarily large distances. One can detect the difference without naming a colour: two neighbouring spins are more likely to agree in the second experiment. There are three bonds per site, so three times the difference of these agreement probabilities is the latent heat per site.

\begin{figure}[tbp]
\centering
\includegraphics[width=.99\linewidth]{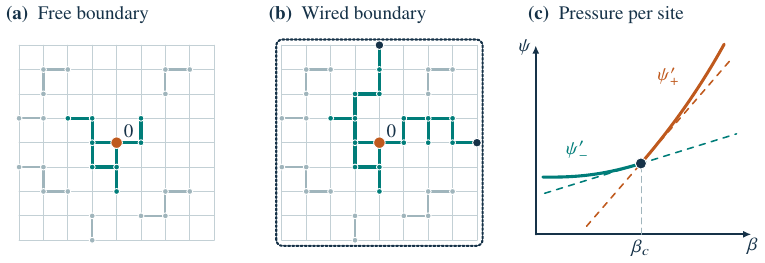}
\caption{Two observables at the same temperature. (a) The free cluster of the origin is finite. (b) In a wired box an open path reaches a boundary vertex; the dotted frame denotes identification, not extra open bonds. (c) The two limiting bond densities determine the left and right slopes of the pressure. The drawings illustrate events and supporting lines; they are not simulation data.}\label{fig:boundary}
\end{figure}

How can a boundary select an ordered state at a temperature where correlations die out so quickly? The point is that the decay statement concerns the \emph{free} state. At a first-order transition, the two boundary conditions can select different infinite-volume states at exactly the same temperature. We will see the distinction in the geometry of random clusters (Fig.~\ref{fig:boundary}).

\subsection{Statement of the result}
In the nearest-neighbour Potts model~\cite{Potts} on $\Z^3$ a spin configuration has weight proportional to
\[
 \exp\left(\beta\sum_{\langle u,v\rangle}\ind_{\{\sigma_u=\sigma_v\}}\right),
 \qquad \sigma_u\in\{1,\ldots,q\}.
\]
Each unoriented nearest-neighbour edge occurs once. Write $\psi$ for the thermodynamic limit of $|\Lambda|^{-1}\log Z_\Lambda$, without a factor of $1/\beta$. In the Fortuin--Kasteleyn random-cluster representation~\cite{FK} let $p=1-\e^{-\beta}$, let $\phi^0_{p,q}$ and $\phi^1_{p,q}$ denote the infinite-volume free and wired measures, and put
\[
 \theta^i(p)=\phi^i_{p,q}(0\conn\infty),\qquad
 p_c=\inf\{p:\theta^1(p)>0\},\quad \beta_c=-\log(1-p_c).
\]
In this representation clusters are connected components of open edges. For integer $q$ the Edwards--Sokal coupling~\cite{ES} gives each free cluster a uniformly chosen colour, independently of the others. With a fixed boundary all boundary sites are identified, or \emph{wired}, and their cluster is given colour~1. Thus the probability of a path from the centre to the boundary measures exactly how much of the boundary bias survives, after normalization. Write $D_r$ for the event of an open path from 0 to lattice $\ell^1$-distance~$r$.

\begin{theorem}\label{mainthm}
For every real $q\ge19$ on the simple cubic lattice,
\begin{align}
 \phi^0_{p_c,q}(D_r)&\le \min\{1,1400\exp(-3r/5000)\}\qquad(r\in\mathbb N),\label{arm}\\
 \theta^0(p_c)&=0,\qquad \theta^1(p_c)>0.031,\label{coex}\\
 \psi'_+(\beta_c)-\psi'_-(\beta_c)&>6.6\times10^{-8}.\label{latent}
\end{align}
For nonintegral $q$ the pressure is defined using the partition function in \eqref{FK}. In particular, for every integer $q\ge19$ the zero-field ferromagnetic Potts model has a first-order phase transition.
\end{theorem}

The last two constants are rigorous lower bounds, not predictions of the sizes of the jumps. The number 19 is a sufficient condition. Neither the proof nor the statement presupposes monotonicity of the order of the transition in $q$.

\subsection{What is known at the transition?}
For every $q\ge1$, connections decay exponentially at each fixed $p<p_c$ by the sharpness theorem of Duminil-Copin, Raoufi and Tassion~\cite{DRT}. The question is whether the rate stays positive all the way to $p_c$. The square lattice illustrates both possibilities. For $1\le q\le4$ the transition is continuous and the critical two-point function does not decay exponentially~\cite{DST}. For $q>4$ there is exponential decay in the critical free state and percolation in the critical wired state~\cite{DG}.

On the cubic lattice, spontaneous magnetization vanishes continuously for the Ising model, $q=2$~\cite{ADS}. What happens if we add a third colour? Finite-size studies indicate a weak first-order transition for $q=3$~\cite{JV}; simulations for $4\le q\le10$ give estimates of the latent heat~\cite{BBD}. The conjecture recorded in~\cite[Conjecture 2]{DCP} predicts discontinuity for every pair of integers $d,q\ge3$. Theorem~\ref{mainthm} gives no conclusion for $3\le q<19$ in dimension three.

One can make progress by taking either the number of colours or the dimension large. At fixed dimension $d\ge2$, Koteck\'y and Shlosman~\cite{KS} proved a first-order transition for sufficiently many colours. Laanait and coauthors~\cite{LMMS} developed a contour theory in the random-cluster representation, extending bulk results to noninteger cluster weights. In the other direction, Biskup and Chayes~\cite[Theorem 2.1]{BC} proved a jump for each fixed integer $q\ge3$ in sufficiently high dimension. Their argument does not identify the jump point with the first appearance of magnetization. Two recent preprints locate a jump at that first appearance for every integer $q\ge3$: Graham~\cite{Graham} for $d\ge10^9$ and Pei~\cite[Theorem 1.1]{PeiD} for $d\ge25$.

Here we fix $d=3$. The closest comparisons are Pei's two preprints. Counting oriented cuts gives the integer range $q\ge170$~\cite[Theorem 1.1 and Sect.~5]{PeiD}; a spanning-tree estimate gives $q\ge157$~\cite[Theorem 1.4]{PeiC}. Both statements include exponential decay in the critical free state and a strict pressure derivative gap. Relative to the latter, Theorem~\ref{mainthm} covers the additional integers 19 through 156. The change requires more than tuning the parameters in~\cite[Proposition 7.1]{PeiC}: even two relaxed conditions from that proposition are incompatible for $3\le Q\le24$ (Appendix~\ref{app:barrier}). This obstruction concerns that comparison alone.

\subsection{Why two surfaces of the same area need different estimates}
Suppose the open cluster of the origin is finite. Fill its holes, so that its outside is connected, and call the resulting set $S$. To bound the probability of a long connection, one can sum over the possible outer edge boundaries of $S$. In a Peierls argument~\cite{Peierls} one often fixes the number $m$ of edges, counts the possible boundaries of that size, and multiplies by the largest probability of any one of them. There is a loss in taking the maximum before doing the sum. The shapes which are easiest to realize need not be the ones which are most numerous.

How much can be gained by improving the count? Balister and Bollob\'as~\cite{BB} give bounds for regions of prescribed surface area on the lattice. On general graphs, Easo, Severo and Tassion~\cite{EST} characterize when the number of minimal cuts separating a vertex from infinity has a uniform exponential bound. For our problem, the base of the exponential matters. In three dimensions Pei's two counts give upper bounds of $2.342$ and $2.309$, respectively, on the exponential growth rate per edge for finite cuts through a given edge; see~\cite[Lemma 5.1]{PeiD} and~\cite[Theorem 1.1]{PeiC}. Neither number records which shapes are likely.

The second estimate rests on a particularly useful observation. Fix an edge $e$ and draw a uniform spanning tree on a large torus. Suppose that $e$ is the only tree edge crossing a given cut. Deleting $e$ from the tree then recovers the two sides of the cut. For distinct cuts through $e$ these events are disjoint. In the proof of~\cite[Theorem 1.1]{PeiC}, the lower bound on their probabilities depends only on the area.

We keep the disjointness argument but change the experiment. Suppose two interfaces have equal area, and one is much more likely in the physical model. We can afford to give that interface a larger share of the counting probability if we give less to the other. The question is whether one random experiment can make this allocation for all shapes at once.

\begin{figure}[tbp]
\centering
\includegraphics[width=.94\linewidth]{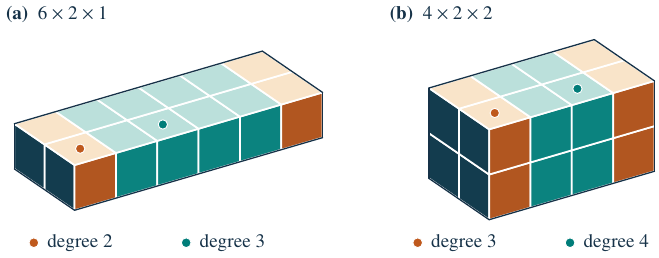}
\caption{Equal boundary size does not mean equal local geometry. Each cube represents a site. (a) A $6\times2\times1$ block has four sites of internal degree two and eight of degree three. (b) A $4\times2\times2$ block has eight of degree three and eight of degree four. Both have 40 outgoing edges. The cost in \eqref{score} distinguishes them.}\label{fig:boxes}
\end{figure}

Consider, for example, the two boxes in Fig.~\ref{fig:boxes}. Each has 40 edges leading out of it. In the thin box a corner has just two neighbours available for a path to the origin. In the thicker one it has three. For these two examples, with the finite box labelled 0, our physical costs are $24.615037420$ and $24.365804652$, respectively. One can check them directly in \eqref{score}: every interior site is an endpoint, there are no leaves, and each exterior endpoint meets one cut edge. The geometry matters a second time when we try to describe the boundary efficiently. It is useful to keep both dependences until we compare the two costs.

\subsection{Counting by a second experiment}
Imagine drawing a random collection of surfaces, with the rule that an edge can belong to at most one surface. For a fixed edge, the probabilities of drawing the various surfaces through it then sum to at most one. If a surface of area $m$ is at least $C^{-1}\e^{\eps m}$ times as likely to appear in this experiment as in the physical model, then the physical probabilities sum to at most $C\e^{-\eps m}$ at that area. The problem is to design one experiment that works for every shape.

Here is the comparison in its simplest form. Write $D(S)$ for a lower bound on the negative logarithm of the probability of $S$, up to a prefactor. In a separate experiment, draw a two-valued spin configuration, make one simultaneous random update, and divide all edges with unlike endpoints into groups. We ask for the probability that $\partial_E S$ occurs as one \emph{whole group}. We prove a lower bound $\tfrac12\exp[-J(S)]$ for this probability. The experiment does not take $S$ as input. Thus two different boundaries through the same edge compete for the same probability mass. Summing over translations gives
\[
 \sum_{[S]:\,|\partial_E S|>34} |\partial_E S|\,\e^{-J(S)}\le6.
\]
Here $[S]$ denotes a translation class and we sum only over the surfaces to which our estimates apply. The issue is now whether this way of describing a boundary is cheap enough for that very boundary. We show that
\[
 D(S)-J(S)\ge0.0003\,|\partial_E S|.
\]
Why include a random update? Without it, a natural way to produce an interface is to start with positive spins along both of its faces and reverse the spins on one side. This misses inputs that are already nearly right. The update can repair a few wrong signs, even two on opposite ends of a cut edge. Their probability is part of the count. The gain has to be weighed against the risk of spoiling correct signs. The neighbourhood of each endpoint controls both effects.

In the wired case we also have to count holes; compare the analysis of a colour component in~\cite[Sect.~5.3]{PeiD}. A single large region separated from the boundary is unlikely, but the box can contain many such regions. Estimating each separately would repeat a boundary factor exponential in the area of the box. Instead we specify an unordered family of holes and recover them together from a \emph{single} output. The boundary factor is then paid once, and disappears after taking a logarithm and dividing by the volume.

\subsection{Fluctuations on the free side}
What does the disordered state look like on large scales? One way to ask is to count the sites of each colour in a large box. Garet~\cite{Garet} proved central limit theorems for such counts in cluster colourings. Here we ask for the joint fluctuations of averages with arbitrary smooth weights, at the transition itself.

For integer $q$, represent the colours by the vertices of a centred regular simplex in $\R^{q-1}$, scaled so that each spin $S_x$ has norm one. Let $\chi_n=\sum_{x\in[-n,n]^3}\phi^0_{p_c,q}(0\conn x)$. Theorem~\ref{mainthm} supplies the finite susceptibility required in~\cite{Qiu}.
\begin{cor}\label{white}
For integer $q\ge19$, in the critical free state the fields
\[
 \Phi_n(f)=(n^3\chi_n)^{-1/2}\sum_{x\in\Z^3} f(x/n)S_x,
 \qquad f\in C_c^\infty(\R^3),
\]
converge in law as local random distributions to vector white noise with covariance $\frac{1}{q-1}I_{q-1}\int_{\R^3}f g$. All joint moments on test functions converge.
\end{cor}
\begin{proof}
Two sites in the same cluster have the same colour; sites in different clusters have independent centred colours~\cite{ES}. By the symmetry of the simplex,
\[
 \E[S_0 S_x^{\mathsf T}]=\frac{I_{q-1}}{q-1}\,\phi^0_{p_c,q}(0\conn x).
\]
A cluster of radius $R$ has at most $(2R+1)^3$ sites. Hence \eqref{arm} gives all moments of the cluster size, including its mean $\chi=\lim_n\chi_n$. This proves the hypotheses of \cite[Theorem 1.4(i), Eq.~(1) and Sect.~9.1]{Qiu}. Appendix~\ref{app:white} gives a direct proof in the present setting.
\end{proof}
Thus two weighted averages over disjoint macroscopic regions become independent in the limit. Nearby lattice spins remain correlated: $\chi_n$ measures the contribution of these correlations to the variance. The Gaussian limit describes fluctuations \emph{within the disordered phase}. It says nothing about the fluctuations of the wired state or of a mixture of phases.

\subsection{How to read the proof}
The proof is organized around Proposition~\ref{three}. Section~\ref{critical} uses only its three assertions to prove the theorem. Sections~\ref{physical}--\ref{transport} bound the probability of a given pattern from above. Sections~\ref{ising}--\ref{coding} bound the chance of recovering it from below. These two arguments can be read separately. They meet in \sect{matching}, where an inequality on the 25 sites within distance two of a vertex is summed over the lattice. Appendix~\ref{app:checks} describes the finite checks. The passage from local inequalities to probabilities on the infinite lattice is analytic.

\section{From Interfaces to a Pressure Jump}\label{critical}

There are two obstacles to reading off the latent heat from interface probabilities. A bound on the sizes of \emph{finite} clusters does not exclude an infinite cluster. We therefore pass to criticality while the length of the path we ask for is still fixed. Even after proving coexistence, we need a quantitative difference of \emph{edge} densities. We obtain it by counting how many extra open bonds are needed to join finite free clusters into an infinite wired cluster.

\subsection{Conventions}
For a finite graph $G=(V,E)$ and an identification $\pi$ of boundary vertices, let $k_\pi(\omega)$ count components after identification, including isolated sites and the boundary component. Put $x=\e^\beta$, $v=x-1$, $n=q-1$, $t=v/(n+x)$ and $y=1+v/q$. Our partition function is
\begin{equation}\label{FK}
 Z^\pi(G;q,v)=\sum_{\omega\subseteq E}v^{|\omega|}q^{k_\pi(\omega)}.
\end{equation}
For integer $q$, expansion of each factor $1+v\ind_{\{\sigma_u=\sigma_v\}}$ gives the usual spin representation. Superscripts 0 and 1 denote no identification and full boundary identification. Surface wiring affects the count, not the set of physical edges.

We recall a few facts used below; see also~\cite{Grimmett}. Given the other edges, an edge is open with probability $p=v/x$ if its ends are connected and with probability $t$ otherwise. Coupling the one-edge updates gives comparison with product laws of parameters $t,p$, monotonicity in the wiring and monotonicity in $x$ at fixed $q$. Conditioning outside a region induces just a partition of its boundary. Thus free box measures increase and wired box measures decrease to their respective invariant limits. Inclusion--exclusion on all-open events determines all cylinder probabilities. For increasing cylinder events the free limit is left-continuous in $p$ (a supremum of continuous functions), the wired limit right-continuous. Monotone couplings pass to the limit by compactness. We use positive association for log-supermodular weights, also after fixing coordinates~\cite{FKG}.

Adding an edge multiplies $Z$ by a number in $[1,x]$ and identifying a surface $R$ changes $\log Z$ by at most $|R|\log q$. Tiling large boxes by cubes of side $N$ costs at most $3\log(x)/N$ per site in seams, apart from a vanishing remainder. This proves the existence of a common pressure for free, wired and periodic boundaries. Counting nonbacktracking paths gives $p_c\ge1/5$; comparison on a coordinate plane with product percolation as $t\uparrow1$ gives $p_c<1$.

\subsection{The interface estimates}\label{patterns}
Connectivity of sets without reference to open bonds will always mean nearest-neighbour connectivity in the underlying lattice. We use two kinds of patterns.

\begin{figure}[tbp]
\centering
\includegraphics[width=.99\linewidth]{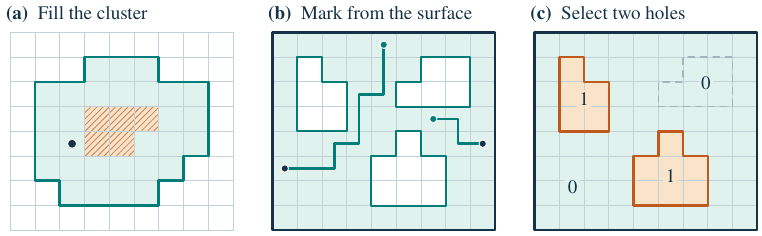}
\caption{Sections through the two constructions. (a) Filling the enclosed component (hatched) leaves only the outer cut. (b) The marked set reaches the frame. (c) Only two holes are specified: the omitted hole, although still unmarked, receives exterior label 0. An event specifying the two cuts must not exclude it.}\label{fig:holes}
\end{figure}

\begin{itemize}
\item In the free state, fill the finite components of the complement of the finite open cluster of 0. The resulting set $S$ has label 0, the outside label 1. Write $E_f(S)$ for this event and put $k=1$.
\item In a wired cube $\Lambda$ of side $N$, mark the vertices connected by an open path to its surface $R$, including $R$. The connected components of the unmarked sites are called holes. Specify any unordered family $\cH=\{S_1,\ldots,S_k\}$ of holes that can occur together. Give their union label 1 and everything else label 0, extending by 0 outside the cube. The event $E_w(\cH)$ allows other holes.
\end{itemize}
Figure~\ref{fig:holes} shows the two constructions. The labels are geometric, not Potts colours. Each finite side and its complement are connected, as is the common complement. Indeed, the marked set is connected through the surface, and each omitted hole neighbours a marked point. The $S_j$ are pairwise nonadjacent. Write $\Gamma_j=\partial_E S_j$, $m_j=|\Gamma_j|$, $\Gamma=\bigsqcup_j\Gamma_j$, $m=\sum m_j$. In the free case write $S_1=S$. We use the following estimates only for nonempty families with every $m_j>34$. Since a connected set contains a spanning tree, $m_j\le4|S_j|+2$; each finite side has at least nine sites.

\begin{prop}[Interface comparison]\label{three}
Let $Q=19$, $\alpha=1.002192186$, $\kappa=1/40$ and $\eps=3/10000$. There are translation-invariant costs $D,J$, defined in \eqref{score} and \eqref{jcost}, with the following properties.
\begin{enumerate}
\item For every $q\ge Q$ and $x>1$, 
\begin{align}
 \phif(E_f(S))&\le(q/p)\e^{-D-\kappa m\log(q/Q)},\label{pf}\\
 \phi^1_{\Lambda,p,q}(E_w(\cH))&\le(q/p)^{|R|}\alpha^k\e^{-D-\kappa m\log(q/Q)}.\label{pw}
\end{align}
\item For any finite list of placed patterns there is a \emph{single} law $\mu$ on collections of pairwise edge-disjoint groups in a common box. For each listed pattern let $\cE$ be the event that each $\Gamma_j$ occurs as a whole group. Then
\[
 \mu(\cE)\ge 2^{-k}\e^{-J}.
\]
Other groups may occur. The box is embedded away from the seam of a large torus; we retain only groups contained in the box.
\item For both kinds of patterns, $D-J\ge\eps m$.
\end{enumerate}
\end{prop}

For instance, for one free pattern the three bounds give
\[
 \phif(E_f(S))\le \frac{2q}{p}\,\e^{-\xi m}\mu(\cE),\qquad
 \xi=\eps+\kappa\log(q/Q).
\]
The direction of the second bound is essential. If the shape is likely, the experiment must recover it often. The experiment cannot do this too often for different cuts through the same edge, since only one group can contain that edge.

Parts 1, 2 and 3 are proved in Sects.~\ref{physical}--\ref{transport}, \ref{ising}--\ref{coding} and~\ref{matching}, respectively. We first prove Theorem~\ref{mainthm} from them. Write $h(m)=\sqrt{m/216}$.

\subsection{The free cluster}
Take finitely many translation classes $[S]$, without dividing by rotations. For each cut edge translate its lower-coordinate endpoint to 0. For a fixed axis the events of recovering the translated boundary as a whole group are disjoint: the base edge belongs to at most one group and the edge boundary determines the finite side uniquely. Indeed, two indicators with the same boundary have constant difference modulo two, zero at infinity. A finite nonempty set has no nonzero translation period. Apply part 2 on one common torus, sum over three axes and exhaust the classes. This gives
\begin{equation}\label{sumj}
 \sum_{[S]} m\,\e^{-J(S)}\le6.
\end{equation}
The translations here are of the auxiliary events and need not preserve the location of the physical root.

If $P_i$ counts the projection of $S$ along axis $i$, then $m\ge2\sum_iP_i$. The Loomis--Whitney inequality~\cite{LW} gives $|S|^2\le P_1P_2P_3$; here it follows by applying Cauchy--Schwarz twice to the projection indicators. Thus $|S|\le(m/6)^{3/2}=m h(m)$. There are at most $|S|$ placements containing 0. For $M>34$ we obtain
\begin{equation}\label{ftail}
 \phif\big(|C(0)|<\infty,\ |\partial_E\operatorname{fill}(C(0))|\ge M\big)
 \le 6(q/p)\sup_{m\ge M}h(m)\e^{-\xi m}.
\end{equation}
If $S$ contains a point $z$ of norm $r$, its projections are connected and $P_i\ge1+r-|z_i|$, so $m\ge4r+6$. Below $p_c$ the root cluster is finite almost surely. Hence \eqref{ftail} bounds the probabilities of $D_r$ uniformly as $p\uparrow p_c$. Pass to the limit for each fixed $r$ by left-continuity and only then let $r\to\infty$. This excludes an infinite atom at $p_c$; a bound on finite clusters alone would not do so.

For $r\ge9$ use $M=4r+6\ge42$, so $q(q/19)^{-m/40}\le19$. From $\sup_{u\ge0}u\e^{-\eps u}=1/(\e\eps)$ the bound is at most
\[
 \frac{570}{\sqrt{216\e\eps}}\e^{-\eps(4r+6)/2}\le1400\e^{-3r/5000}.
\]
For smaller $r$ the assertion follows from the probability bound 1.

\subsection{The wired box: summing whole families}\label{wholefamilies}
Let $g$ be bounded, nonnegative and zero for $m\le34$. We claim that
\begin{equation}\label{wlim}
 \limsup_{N\to\infty}\frac1{N^3}\E_w\sum_{\rm holes}m_j g(m_j)
 \le 6\alpha\sup_{m>34}g(m)\e^{-\xi m}.
\end{equation}
Choose $s>0$ with $s\|g\|_\infty\le\xi/2$ and put
\[
 d_j=\e^{s m_jg(m_j)}-1,\qquad a_s=\alpha s\sup_{m>34}g(m)\e^{-(\xi-s\|g\|_\infty)m}.
\]
The holes need not be independent, and the cost $(q/p)^{|R|}$ must be paid only once. To see how to do this, let $Z_g=\sum_{\rm holes}m_jg(m_j)$. Expanding the product $\e^{sZ_g}=\prod_{\rm holes}(1+d_j)$ before taking expectations gives
\[
 \E_w\e^{sZ_g}=1+\sum_{\cH\ne\varnothing}\phi^1_{\Lambda,p,q}(E_w(\cH))\prod_{j\in\cH}d_j .
\]
Here $\cH$ ranges over compatible unordered families of large holes. This is why $E_w(\cH)$ must allow unspecified holes. Bound the constant term by $(q/p)^{|R|}$ and use $\alpha d_j\e^{-\xi m_j}\le a_s m_j$. By Proposition~\ref{three}, the moment is at most
\begin{align*}
 (q/p)^{|R|}\sum_{\cH}\e^{-J(\cH)}\prod_{j\in\cH}a_s m_j
 &\le(q/p)^{|R|}\E_\mu\prod_{G}(1+2a_s|G|)\\
 &\le(q/p)^{|R|}\exp(6a_sN^3).
\end{align*}
Here $\mu$ is the common auxiliary law and $G$ ranges over groups wholly inside the physical cube. For a fixed output each recovered family selects a subset of groups. No two families select the same subset, since every genuine cut determines its finite side. The factor $2$ per group comes from replacing $\e^{-J}$ by $2^k\mu(\cE)$. The total number of edges in the groups is at most $3N^3$. Jensen's inequality, division by $sN^3$, then $N\to\infty$ and $s\downarrow0$ prove \eqref{wlim}; the suprema converge by the uniform exponential tail.

\subsection{A density bound that survives the limit}
Fix $p>p_c$. Under the infinite wired law an infinite cluster exists almost surely. Here is a short justification. For an increasing cylinder event $A$ supported inside a box $B$ and an exterior event $D$,
\[
 \phiw(A\cap D)\le \phi^1_{B,p,q}(A)\,\phiw(D).
\]
For exterior cylinders this follows by conditioning in larger finite boxes and taking the wired limit; approximation extends it to all exterior events. For a tail event $D$ we can let $B$ increase to the lattice. Applying the bound also to $D^c$ forces equality in the limit. Thus $D$ is independent of all cylinders and hence of itself. Existence of an infinite cluster is a tail event and has positive probability for $p>p_c$.

For $\delta>0$ choose $L$ such that the cube of radius $L$ about 0 meets an infinite cluster with probability at least $1-\delta$. The finite wired box dominates the restriction of the infinite wired law. Truncate open paths at their first visit to the surface. Apart from a boundary layer, each site is within $\ell^\infty$-distance $L$ of a marked point with probability at least $1-\delta$. A hole of boundary size $m$ contains at most
\[
 m\min\{h(m),(2L+1)^3\}
\]
such sites: for the second bound follow a coordinate path inside the small cube until it first leaves the hole. If $P_N$ is the marked set, then its underlying graph is connected, so
\[
 \sum_{\rm holes}m_j\le6|P_N|-2|E(P_N)|\le4|P_N|+2.
\]
Use \eqref{wlim} with $g(m)=(\min\{h(m),(2L+1)^3\}-a)_+$ and $a=34/5$. The function vanishes on small cuts. Consequently
\[
 1-\delta\le(1+4a)\liminf_N N^{-3}\E|P_N|+6\alpha\sup_m(h(m)-a)_+\e^{-\eps m}.
\]
To pass back to an infinite-volume event, fix integers $K>l$ and put $B_K=[-K,K]^3\cap\Z^3$. A marked site more than $K$ from the surface has an open path to distance $l$ in its translate of $B_K$. Whatever the configuration outside that translate, full wiring dominates its induced boundary condition. Hence
\[
 N^{-3}\E|P_N|\le O(K/N)+\phi^1_{B_K,p,q}(D_l).
\]
Let $N\to\infty$ and then $K\to\infty$. The resulting lower bound on $\phiw(D_l)$ is uniform in $p>p_c$: the cutoff $L$, which did depend on $p$, has disappeared. Now take $p\downarrow p_c$ by right-continuity of this cylinder probability, and only then let $l\to\infty$ and $\delta\downarrow0$.

Put $c=216\eps$, $E_{60}(z)=\sum_{j=0}^{60}z^j/j!$ and $T(u)=[2cuE_{60}(1+cu^2)]^{-1}$. For $u>0$, writing $h=u+y$ gives $\sup_h(h-u)_+\e^{-ch^2}\le T(u)$ since $y\e^{-2cuy}\le1/(2cu\e)$. Thus
\begin{equation}\label{density}
 \theta^1(p_c)\ge W_*:=\frac{1-6\alpha T(34/5)}{1+4(34/5)}>0.031.
\end{equation}

\subsection{Counting the edges on which the states differ}\label{edgegap}
The states differ by~\eqref{arm} and~\eqref{density}. Under a monotone coupling this already implies a strict difference of edge densities: if every edge agreed almost surely, the configurations would agree. See also~\cite[Lemma 2.1]{PeiD}. To put a number on the difference we count how many free clusters must be joined to make an infinite wired cluster.

Let $w_i=\phi^i_{p_c,q}(\omega_e=1)$, independent of the edge. The following inequality separates the geometric argument from the numerical choice of cutoff.

\begin{lemma}[Cost of joining free clusters]\label{join}
Let $n_f=|C_f(0)|$ under the critical free measure. For every $M>0$,
\begin{equation}\label{quotient}
 3(w_1-w_0)\ge\frac{\theta^1(p_c)-\E_f(1-M/n_f)_+}{M}.
\end{equation}
\end{lemma}
\begin{proof}
Couple the two measures monotonically and let $I$ be the union of the infinite wired clusters. It is a union of entire free clusters. Inside a cube meeting $I$, restrict to $I$ and contract each free cluster lying strictly in the interior. Identify all remaining pieces of surface-touching free clusters with a single vertex. Every interior cluster has a wired-open path to this vertex: follow an infinite path until it first meets the surface. Thus if there are $k$ interior clusters, at least $k$ edges in the cube are wired-open and free-closed. Indeed the wired quotient has a spanning tree, and no free-open edge can join two quotient vertices.

Give each site of an interior cluster of size $n$ mass $M^{-1}\min(1,M/n)$. The total on that cluster is at most one. Count only sites at distance more than $L$ from the surface with $n\le L$; their clusters are necessarily interior. Use the pointwise inequality
\[
 \ind_I\min(1,M/n)\ind_{n\le L}\ge \ind_I-(1-M/n)_+-\ind_{n>L}.
\]
Each term on the right uses just one marginal, so the coupling need not be translation invariant. Take expectations, divide by the volume and let the side and then $L$ tend to infinity. The expected number of disagreement edges per site tends to $3(w_1-w_0)$ and $n_f$ is finite almost surely by \eqref{arm}.
\end{proof}

\lead{Choosing the cutoff}
Put $b=25/2$ and $M=216b^3=421875$. For a filled shape with $h=h(m)$ we have $n_f\le |S|\le mh=216h^3$. It contributes nothing to the excess unless $h>b$. Counting the placements containing 0 and using \eqref{sumj} gives
\begin{align*}
 \E_f(1-M/n_f)_+
 &\le 6(q/p_c)\sup_{m:\,h>b} h\,[1-(b/h)^3]\e^{-\xi m}\\
 &\le \frac{342}{p_c}\sup_{h>b}(h-b)\e^{-ch^2}
 \le\frac{342T(b)}{p_c}<\frac{0.003112}{p_c}.
\end{align*}
Indeed $h[1-(b/h)^3]\le3(h-b)$ and $m/40>1$ on this range, so $q(q/19)^{-m/40}\le19$.

\lead{From bond density to pressure}
In the variable $\log v$ each finite-volume pressure is convex with derivative the expected open edge count per site. For free boxes, an interior edge probability is squeezed between its value in a smaller free box about that edge and its infinite-volume free value. For wired boxes the inequalities reverse. Discard the surface layer and then increase the smaller box. Passing to the limit in the supporting-line inequalities shows that both limiting densities are subgradients of the common pressure. At differentiability points they agree. Approach criticality through such points from the left for free and from the right for wired. The one-sided continuities then identify the left and right slopes in $\log v$ as $3w_0$ and $3w_1$, respectively. Since $\dd\log v/\dd\beta=1/p$, we obtain, with $r=1/p_c\in[1,5]$,
\begin{align*}
 \psi'_+(\beta_c)-\psi'_-(\beta_c)&=3r(w_1-w_0)\\
 &> r(0.031-0.003112r)/421875>6.6\times10^{-8}.
\end{align*}
The last quadratic is concave, so the endpoint checks suffice. For integer $q$ the derivative on either side equals three times the corresponding nearest-neighbour agreement probability: in the bond coupling an agreeing edge is open with probability $p_c$. For integer $q$, colouring the wired component 1 gives probability $1/q+(1-1/q)\theta^1(p)$ of colour 1 in the bulk, by the same fixed-arm squeeze. Thus the threshold used here is the spontaneous magnetization threshold. This proves Theorem~\ref{mainthm} subject to Proposition~\ref{three}.

\section{The Probability of a Specified Pattern}\label{physical}

Which side has to be connected by open paths? For a filled free cluster it is the inside: every exposed site must reach the root. For a wired hole it is the outside: every exposed neighbour of the hole must reach the surface. We always call the side with this obligation side 0. Side 1 has no such constraint, but loses cycles when the cut edges are removed. These two effects will be estimated separately.

\subsection{The physical cost}
We first give the formula that will be compared with the counting cost. Its three terms have distinct origins. The main term pays for cutting bonds. The next correction records that every exposed site on side 0 needs a route to a target. The last records the loss of cycles on side 1. Section~\ref{transport} explains how to choose the coefficients without knowing the critical temperature.

Call the number of opposite-label neighbours of a site its \emph{deficiency}. A site of positive deficiency is an endpoint; all other sites are full. Endpoints have deficiency between 1 and 5. A site with just one same-label neighbour is a leaf, and this neighbour is its parent. In a wired box we read degrees after extending the exterior by label 0; only actual box edges enter partition functions. There are no adjacent leaves and every site has a nonleaf neighbour of its own label, since each component has at least nine sites. Leaves are counted before any deletion.

Let $m^{(i)}$ count cut edges with a label-0 endpoint of deficiency $i$. For each such \emph{site}, count directed steps to its same-label neighbours once. Let $B_i^{\to},F_i^{\to}$ be their totals, by whether the destination is an endpoint or full. Their sum is $(6-i)m^{(i)}/i$. At a label-1 endpoint $w$ let $l_a$ be the number of cut edges along axis $a$, $j=\sum_a l_a$, and define
\[
 c_{\rm end}(w)=2-j/2-2\prod_{a=1}^3(1-l_a/2),\qquad C_+=\Big(\sum_w c_{\rm end}(w)\Big)_+.
\]
The positive part applies to the sum, not to individual summands. Set $B=10^9$. All entries in Table~\ref{prices} are integers in units of $1/B$.
\begin{table}[tb]\centering
\caption{Physical coefficients. The last column is $h_i=t_i^*+R_*$.}\label{prices}
\begin{tabular}{crrrr}\toprule
$i$ & $Bf_i$ & $Ba_i$ & $Bt_i^*$ & $Bh_i$\\\midrule
1&625083058&43099&265296&1765969\\
2&607969823&209410&743224&2243897\\
3&608347493&710213&1940549&3441222\\
4&622797596&2336190&4049262&5549935\\
5&673758770&9241281&4874156&6374829\\\bottomrule
\end{tabular}\end{table}
Set
\begin{align*}
 B(R_*,L_*,Z_*,H_*)&=(1500673,710071,53356,29681094),\\
 B(X_1,\ldots,X_5)&=(4869084,14196833,41770830,126389897,422464525).
\end{align*}
At a label-0 centre $u$ of deficiency $i$, let $I_u$ be the multiset of deficiencies of its same-label neighbours. Let $l$ count its positive entries and $k_u$ its entries equal to 5. With $X_0=0$, set
\[
 C(u)=\begin{cases}
 P_{i,k_u},&i>0,\\
 Z_*l(6-l)+\ind_{\{k_u>0\}}\big(H_*+X_{k_u}-\sum_{j\in I_u,\,j>0}t_j^*\big),&i=0.
 \end{cases}
\]
In order $i=1,\ldots,5$ the rows $B(P_{i,0},\ldots,P_{i,5-i})$ are
\begin{align*}
 &(0,43369,18332985,75000000,100000000),\quad(0,18123305,50000000,75000000),\\
 &(0,25000000,50000000),\quad(0,25000000),\quad(0).
\end{align*}
In particular, a full parent replaces all the $t_j^*$ entering it, not the $R_*$ terms. The resulting correction is nonnegative since $H_*\ge6\max_j t_j^*$. Our cost is
\begin{equation}\label{score}
 D=\sum_{i=1}^5\big(m^{(i)}f_i+B_i^{\to}a_i+F_i^{\to}h_i\big)
 +\sum_{u:\,0}C(u)+L_*\sum_{w:\,1}c_{\rm end}(w).
\end{equation}
Here and below the last sum is over endpoints. All sums have finite support.

\subsection{Cycle rank on side 1}
Write $P=\psi$, $\Phi=P-\log q-3\log y$ and $\Delta=P-3\log x=\log[q(y/x)^3]+\Phi$. Add sites in lexicographic order with edges to their predecessors. Subtract $\log q$ per site and $\log y$ per edge from the log partition function. The remaining increment for a new edge with ends $a,b$ is
\[
 \log(1+nt\Pr^0(a\conn b)),
\]
by conditioning on earlier edges. It increases with the earlier graph. The full three-edge increment in the infinite past is $\Phi$: truncate the past to a fixed radius for a lower bound away from the boundary, use the infinite past for an upper bound, and let the box and then the radius grow. In \sect{transport} we give numbers $\phi,\lambda\ge0$ such that a full step containing a specified finite past window earns at least $\phi$, and the third edge in any order earns at least $\phi/2+\lambda$.

In the remaining graph suppose $k'$ predecessors belong to $l'$ components of the \emph{deterministic} past. The increment of the cycle rank $|E|-|V|+\#\mathrm{components}$ is $J'=k'-l'$. If $J'=0$, all edges are bridges and the loss from a full step is at least $\phi$. If $J'=1$, add a pair in the same component first. Any remaining edge is a bridge. In the full graph the pair earns at least as much and the last edge earns at least $\phi/2+\lambda$. For $J'=2$ use monotonicity.

Write $N_i$ for the number of retained steps formerly full with $J'=i$, $i=0,1$. In the wired problem the union $\mathcal U$ of the specified holes has $3|\mathcal U|-m/2$ edges and $k$ components. Compare each step to the infinite past. Since $\sum J'=2|\mathcal U|-m/2+k$,
\[
 Z^0(\mathcal U)\le \e^{P|\mathcal U|}y^{-m/2}\exp[-\phi(m/4-k/2)-\lambda N_1].
\]
For the free problem compare a large box $L$ before and after deleting $S$. Both graphs are connected: paths in the connected exterior can be rerouted along the shell of $L$. Removing $3|S|+m/2$ edges loses rank $2|S|+m/2$. Of this, $2|S|$ comes from the removed sites themselves, each with normalized gain tending to $\Phi$. Thus the rank lost on \emph{retained} sites is $m/2$. This loss is local: if all predecessors and their pairwise past square corners survive, any two predecessors are still joined by a two-step path in the past. In particular the steps at the box wall keep their original rank. For fixed $S$ and sufficiently large $L$, every retained step that loses rank therefore had the entire required past window before deletion. At all other retained steps monotonicity suffices. This yields
\[
 \frac{Z^0(L\setminus S)}{Z^0(L)}\le\e^{-P|S|+o(1)}y^{-m/2}\exp[-\phi m/4-\lambda N_1(L)].
\]
Here the limit is for fixed $S$. The following bound is applied before taking the limit.

Let $k_*=k$ in the wired case and 0 otherwise. Then $N_1+2N_0=m/2-k_*$. Let $n_s$ count label-1 sites missing $s$ of the three backward edges because of the cut. Births of components with no predecessor are balanced by mergers, with $k_*$ components left over (the original box corner cancels the final component in the free case). Thus the total number of components lost in mergers is $n_3-k_*$. A rank-zero step retaining at least two edges consumes at least one such merger. Hence
\[
 N_0\le n_2+2n_3-k_*,\qquad N_1\ge m/2-2n_2-4n_3+k_*.
\]
Since $\sum s n_s=m/2$, dropping $k_*$ gives the sum of $2\ind_{s>0}-s$. Average over the eight choices of backward directions. Its mean per site is $c_{\rm end}(w)$. The same probability is bounded in every direction, so we can average log bounds and retain $\lambda C_+$, with $0\le C_+\le m/2$.

\subsection{Reweighting before relaxing the connection event}
For the physical calculation write $i_u$ for the deficiency and $d_u=6-i_u$ for the same-label degree. Let $Y$ be the actual label-0 domain, $\B$ its endpoints, and $R_t$ the target. In the wired case $R_t=R$. In the free case the original target is the root. For the estimate we choose a nonleaf endpoint of $S$ as a new target, writing $R_t$ for its singleton. Such a site exists: otherwise deleting the leaves leaves a connected set of full sites. An adjacent full pair can be translated one step in a perpendicular direction; the two new sites are adjacent and each has an old neighbour, hence both are full. Iteration contradicts finiteness. With at most one full site the set would have at most seven sites. A wired surface site cannot be a leaf in the extended geometry.

On the original event all cut edges are closed and every site of $\B$ reaches the original target. Conversely these conditions suffice: in the free case no complementary path from the unoccupied interior can cross the ring of cluster sites, and in the wired case each selected hole is isolated and all its exterior neighbours marked. In particular the free event for a fixed shape is a cylinder event.

Put $T=Y\setminus(\B\cup R_t)$ and let $C_T$ count open clusters wholly in $T$. On the original event the component count in $Y$ is $1+C_T$: all vertices of $\B\cup R_t$ lie in one component (after wiring, if applicable), and every other component is contained in $T$. Even if the original root lies in $T$, its cluster meets $\B$ and is not counted by $C_T$. We first replace the cluster weight by $q\,q^{C_T}$ on the event. Only then do we drop the requirement that the root itself reach $R_t$. Under product bonds of density $p$, expand $H(T)=\E_p q^{C_T}$ by assigning each counted cluster weight 1 (grey) or $n$ (red). This is the splitting $q=1+(q-1)$ used in the Chayes--Machta colouring~\cite{CM}, applied here only to clusters wholly in $T$. With
\[
 z=n/x^6,\quad h=z/(1+z),\quad D_g=v(1+x/n),\quad
 \rho=(\Delta-\log(1+z))/6,
\]
the red set $A\subseteq T$ has weight
\[
 W(A)=z^{|A|}x^{|E(A)|}Z^0(A;n,v)/n^{|A|},\qquad H(T)=\sum_{A\subseteq T}W(A).
\]
Indeed, closure of the edges leaving $A$ gives $x^{-6|A|+2|E(A)|}$ and summation inside gives $x^{-|E(A)|}Z^0(A;n,v)$. Conditional on $A$ before imposing success, the remaining bonds are independent. The contribution from $Y$ is therefore at most
\begin{equation}\label{red}
 qx^{|E(Y)|}H(T)\,\E_{W/H(T)}\Pi(Y\setminus A),
\end{equation}
where $\Pi$ is the product-bond probability that all nontarget endpoints reach $R_t$.

\subsection{A boundary correction from a random ordering}
In a large cubic torus $V$ allow all red subsets, but retain only induced edges from an allowed set $J$. The sums for $J=\varnothing,E(T),E(V)$ are respectively $(1+z)^{|V|}$, $(1+z)^{|V|-|T|}H(T)$ and $Z^0(V;q,v)/x^{3|V|}$ by the same expansion. The normalized $n$-cluster partition function with isolated sites restored is increasing and log-supermodular in the edges, by the incremental formula above. Induction of edges preserves intersections and adds edges on unions. The red law is therefore log-supermodular, also with any positive site weights. Adding an allowed edge $ab$ gives pointwise multiplier
\[
 1+\ind_{a,b\in A}\big[D_g+xv(1-1/n)\Pr^0_{A,J;n}(a\conn b)\big].
\]
It increases in $A,J$. Positive association~\cite{FKG} thus increases the red law and, by taking expectations, makes the log sum supermodular in $J$. Nonnegative additional log fields give conditional red odds at least $z$ and domination of independent sites of density $h$.

\begin{figure}[tbp]
\centering
\includegraphics[width=.94\linewidth]{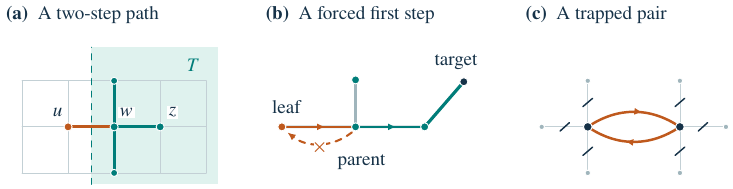}
\caption{Local constraints, shown in a plane. (a) An exterior step $u w$ can increase the increment of each inner edge $wz$ in \eqref{wedges}. (b) A leaf must point to its parent, but a path from the parent to the target cannot start by returning to that leaf. (c) If the only outgoing arrows at two adjacent nontarget sites point to one another, neither site can reach the target.}\label{fig:local}
\end{figure}

Order the torus edges uniformly at random. For a fixed edge $e$ its full log increment $I_e$ has expectation $2\rho_V$, where $\rho_V$ is defined as $\rho$ with torus pressure. Indeed the $3|V|$ increments are identically distributed and sum to $6|V|\rho_V$. Write $I_e^T$ for the increment in the order restricted to $E(T)$. If $\Delta_V$ denotes the torus version of $\Delta$, telescoping gives
\[
 \Delta_V|T|-\log H(T)
 =\rho_V|\partial_E T|+\sum_{e\in E(T)}\E(I_e-I_e^T).
\]
Each difference is nonnegative. We keep part of it for every two-step path entering $T$ and then staying in $T$. Set
\[
 b=D_gh,\quad \ell=\log(1+b),\quad M=bh/(1+bh),\quad
 W_r=M(\ell/2-2\rho)_+.
\]
Fix one inner edge. Starting from its restricted past, restore \emph{only} earlier edges from either end to $T^c$, one by one (Fig.~\ref{fig:local}a). Each exterior end is isolated when introduced: two such edges cannot have the same exterior end, since the graph has no triangles. Integrating each out adds log field $\ell$ at its inner end $w$. During this increase, if $I'$ is the current inner-edge increment and $P_w$ the preceding red probability,
\[
 I_e\ge I'\ge\log(1+bP_w)\ge\ell P_w,\quad P_w\ge h.
\]
The derivative of $I'$ in that field is the change in red probability, $(1-\e^{-I'})(1-P_w)\ge M(1-I_e/\ell)_+$, since extra weight occurs only with both ends red. For the event $A$ that a particular exterior edge precedes $e$, integration over its field gives an expected gain of at least
\[
 M\E[\ind_A(\ell-I_e)_+]\ge M\big(\ell/2-2\rho_V\big)_+ .
\]
Here $\Pr(A)=1/2$ and $\E[\ind_A I_e]\le\E I_e$; independence would be false in general. These gains telescope for the fixed inner edge, and its partially restored increment is at most $I_e$. Sum over inner edges and send $|V|$ to infinity for fixed $T$. With $d_T(w)$ the number of neighbours in $T$,
\begin{equation}\label{wedges}
 \Delta|T|-\log H(T)\ge\sum_{w\in T,\,u\notin T:\,u\sim w}\big[\rho+d_T(w)W_r\big].
\end{equation}
In particular $\rho\ge0$ by the torus sums. We retain only $u\in\B\setminus R_t$. A full site with $l$ incoming endpoint steps has $l(6-l)$ such two-step paths before target exclusions.

\subsection{Removing leaves and excluding two-cycles}
Explore backwards from the targets. An undirected edge is queried at most once, when just one endpoint has been reached. We may instead use independent oriented arcs and query the arc from the unreached end. The reached set has the same law. In the oriented description, outgoing arcs at distinct vertices are independent. Define, for $d=6-i$,
\begin{align*}
 s_d&=-\log(1-x^{-d}),&g_i&=v/(x^d-1),\\
 A_i&=g_1(g_i-g_1/2),&T_i&=(h/6)[1-(1-g_i)^6].
\end{align*}
A nontarget endpoint cannot begin a simple path to a target through one of its $k_u$ leaf neighbours. The original leaves themselves use $d=1,k_u=0$. If $r'$ of the $d-k_u$ remaining directions lead to red sites, the chance of an available arc relative to $1-x^{-d}$ is
\[
 \e^{-(s_{d-k_u}-s_d)}\left(1-\frac{x^{r'}-1}{x^{d-k_u}-1}\right)
 \le\e^{-(s_{d-k_u}-s_d)}(1-g_i)^{r'},
\]
using $x^{r'}-1\ge r'v$. If no direction remains the probability is zero. A full nontarget parent $w$ must be nonred and have an arc to a nonleaf, a further factor at most $1-x^{-(6-k_w)}$ using only its own tail.

We use the other two local restrictions illustrated in Fig.~\ref{fig:local}b,c. After conditioning the required endpoint tails to be nonempty, the probability that a retained neighbour is the sole choice is $v/(x^{d-k_u-r'}-1)\ge g_i$. Two adjacent nonleaf nontarget endpoints cannot choose only each other. In excluding these bad pairs successively, a given bad pair is independent of the prohibitions on disjoint pairs and implies all prohibitions on intersecting pairs. Indeed, let $B$ be this bad pair, $D$ the prohibitions on previously treated disjoint pairs and $A$ those on intersecting ones. Then $\Pr(B\mid D\cap A)=\Pr(B\mid D)/\Pr(A\mid D)\ge\Pr(B)$ whenever the conditioning is defined. If a conditioning event is null, the desired success probability is already zero. Its negative-log contribution is at least $g_i g_j\ge A_i+A_j$, since the difference is $(g_i-g_1)(g_j-g_1)$. No such contribution is claimed on a leaf edge.

The remaining function of the red set decreases under inclusion. Since the red law dominates the independent $h$ law, using that product law gives an upper bound on its expectation. A full parent contributes $\log(1+z)$ instead of all incident red-avoidance costs. For an ordinary full site, pad the factors $1-g_i$ to six with ones. The inequality
\[
 -\log(1-h+h\prod b_j)\ge h(1-\prod b_j)\ge(h/6)\sum_j(1-b_j^6)
\]
gives $T_i$ per incoming endpoint step.

\subsection{Combining the sides}
Let $\B'=\B\setminus R_t$, $\B''$ be $\B'$ without original leaves and $\cP$ be the full nontarget parents. The additional cost obtained above is
\begin{align*}
 \mathcal L={}&\sum_{u\in\B'}(s_{d_u-k_u}-s_{d_u})+\sum_{uv\in E(\B'')}(A_{i_u}+A_{i_v})\\
 &+\sum_{u\in\B',\,w\sim u,\,w\in T}(\rho+d_T(w)W_r+\ind_{w\notin\cP}T_{i_u})
 +\sum_{w\in\cP}(\log(1+z)+s_{6-k_w}).
\end{align*}
In a wired cube the free partition function is at least $\e^{PN^3}x^{-3N^2}$ by tiling. A spanning tree of the surface with $M'$ open edges leaves at most $|R|-1-M'$ mergers on wiring. Domination by independent $t$ bonds gives
\[
 Z^1(\Lambda)\ge q^{1-|R|}\e^{PN^3}x^{-3N^2}(1+nt)^{|R|-1}.
\]
Here $|E(Y)|=3|Y|-m/2-3N^2$, with the last term absent in the free case. In the wired ratio the two factors $x^{-3N^2}$ cancel. In both cases the surviving volume and bond factors from side 1, \eqref{red} and \eqref{wedges} are
\[
 \e^{-P|Y|}y^{-m/2}x^{3|Y|-m/2}\e^{\Delta|T|}
 =(xy)^{-m/2}\e^{-\Delta|Y\setminus T|}
 \le (xy)^{-m/2}\e^{-\Delta|\B|}.
\]
Here $\Delta\ge0$ and $\B\subseteq Y\setminus T$. In the free case we have taken the large-box limit with $S$ fixed. Put
\begin{equation}\label{base}
 D_i=i[\tfrac12\log(xy)+\phi/4]+\Delta+s_{6-i}.
\end{equation}
The event probability is bounded by
\begin{equation}\label{before}
 q^{|R_t|}\e^{k_*\phi/2}\exp\left(-\sum_{u\in\B}D_{i_u}-\lambda C_+-\mathcal L
 +\sum_{u\in\B\cap R_t}s_{6-i_u}-\mathcal S\right),
\end{equation}
where $\mathcal S=0$ for free and $(|R|-1)\log(1+nt)$ for wired. It remains to bound these costs by the fixed coefficients of \eqref{score} for every temperature.

\section{Uniformity in Temperature and Cluster Weight}\label{transport}

There is no need to locate $\beta_c$. We compare two explicit lower bounds for $\Delta$, one from each phase, at a common reference point $(Q,a)=(19,2.902163751)$. A subscript 0 denotes this point. In particular $n_0=18$. We differentiate only the bounds, never the infinite-volume pressure.

Here is the reason for using two bounds. Write $\Delta=P-3\log x$ as in \sect{physical}. The estimate $U$ below starts from independent bonds and is useful on the disordered side. The estimate $G$ starts from a nearly constant colour and is useful on the ordered side. Each is a lower bound wherever we use it. Their near equality at the reference point makes it inexpensive to start with the smaller value and then follow either estimate. In particular $a$ is not being identified with $\e^{\beta_c}$. The role of $Q=19$ is to provide a starting point with enough slack in the final local comparison. Extension to all real $q\ge Q$ will follow from inequalities along explicit paths, not from monotonicity of the order of the transition.

\subsection{A window in the lexicographic past}
In the strict past of 0 keep sites for which the sum of the two smallest graph distances to $-e_1,-e_2,-e_3$ is at most 6. The induced graph has 49 vertices and 89 edges. In its free law at the reference point let $N'$ be the number of open edges and $J'$ the number of connected pairs among the three predecessors. Set
\begin{align*}
 p_2&=n_0t_0^2J',\qquad p_3=n_0(n_0-1)t_0^3\ind_{J'=3},\qquad \gamma=\E_0(p_2+p_3),\\
 j_*&=\E_0[N'(p_2+p_3)+2p_2+3p_3]/\gamma,\\
 U_*&=\max_{b<c}n_0t_0^2\Pr_0(-e_b\conn-e_c).
\end{align*}
Conditionally on the past, the factor for adding the site and its three edges, divided by $Qy_0^3$, is $1+p_2+p_3$. Indeed a subset $F$ of open new edges contributes $v_0^{|F|}Q^{-\#\{\text{old clusters hit}\}}$ before division by $y_0^3$. For two edges the excess is just $n_0t_0^2$ when the predecessors are connected.

For the desired parameters set
\[
 r=\frac{Q(\min\{x,a(q/Q)^{1/4}\}-1)}{q(a-1)}\in(0,1].
\]
The upper bound uses decrease of $(x-1)/x^4$ for $x\ge a$. Replacing the parameters by $(Q,1+r(a-1))$ decreases both $v$ and $v/q$, hence also $p,t,nt$. Use heat-bath comparison and the increasing edge increments. At the reduced point $t'\ge rt_0$ and the old graph is tilted by $r^{N'}$. The normalized full-step excess is at least
\[
 \frac{\E_0[r^{N'}(r^2p_2+r^3p_3)]}{\E_0 r^{N'}}
 \ge \gamma r^{j_*}(1-t_0+t_0r)^{-89}.
\]
For the numerator use Jensen with masses $p_2,p_3$ and exponents $N'+2,N'+3$; for the denominator use product domination. Round $j_*$ upwards to $\bar j=12.640877750$ and $\gamma$ upwards to $\bar\gamma=.00438437046637$. Take
\begin{align*}
 F(r)&=r^{\bar j}(1-t_0+t_0r)^{-89},\qquad \phi=\log(1+\gamma F(r)),\\
 \Delta&\ge U:=\log[q(y/x)^3]+\phi.
\end{align*}
Let $\mu=\bar j-89t_0\ge4$, $L=\mu\bar\gamma$. The logarithmic derivative $D_r^*=\bar j-89t_0r/(1-t_0+t_0r)$ of $F$ is at least $\mu$ and its derivative in $\log r$ has absolute value at most $89t_0<\mu(\mu-1)$. Hence $F\le r^4$, $FD_r^*/r$ increases to $\mu$, and $0\le\partial_{\log r}\phi\le Lr$. In particular $\e^{\phi/2}\le1+\bar\gamma/2\le\alpha$.

Just before adding the third edge, two edge-disjoint paths of length three join its endpoints via the other two edges and past square corners. Product comparison bounds the net increment below by
\[
 \log[1+n_0(t')^4(2-(t')^3)]\ge\log[1+n_0t_0^4(2-t_0^3)r^4]\ge\phi/2,
\]
using $rt_0\le t'\le t_0$ and $\bar\gamma<2n_0t_0^4(2-t_0^3)$. In the \emph{same reduced window} the first two edges earn at most $\log(1+U_*)$. Thus the third earns at least $\phi/2+\lambda$, where $\lambda=[\phi/2-\log(1+U_*)]_+$. Only this lower bound is transferred to the original graph.

\subsection{An ordered lower bound}
We use a loop expansion: choose the one-site weights so that a selected subgraph with a leaf contributes zero. This cancellation is familiar from the loop series of Chertkov and Chernyak~\cite{CC}. For a related nonnegative expansion on regular graphs see the proof of~\cite[Theorem 3.41]{BBC}; compare also the ordered trial in~\cite[Sect.~3.2]{PeiD}. Here the empty subgraph alone would lose useful information. We keep explicit contributions from small connected subgraphs and control how the resulting bound changes with the parameters.

We need the bound on $q=Q(x/a)^4$, $x\ge a$, and on horizontal rays to its right at fixed $q$. From the torus expansion on side 0, using just the edge multiplier $1+D_g$ for a red pair, $\Delta$ dominates the pressure of a gas with site variables $s_u\in\{0,1\}$, activity $z$ and factors $1+D_gs_us_v$. Put
\[
 \beta_*=.103989504,\quad C=(1+\beta_*)^5,\quad e(z)=\frac{Cz}{1+Cz},\quad
 w_*=\frac{\beta_*}{1+\beta_*},\quad c_0=1.4710.
\]
Use the small root and its associated weight
\begin{equation}\label{smallroot}
 \frac{\eta}{1-\eta}=z(1+D_g\eta)^5,\quad 0<\eta\le e(z),\qquad
 w=\frac{D_g\eta(1-\eta)}{1+D_g\eta}.
\end{equation}
Here is uniform control of this root. Dots denote differentiation in $\log x$. Set $W=a/(n_0+a)$ and $\mathcal Y=(3a-4)/(n_0+a)$. On the power curve $\dot{\log(n+x)}=4-(3x-4)/(n+x)>1$, so $x/(n+x)$ decreases. The derivative is at least $4-3W>\max\{a/(a-1),3a/(3a-4)\}$, so $t$ and $(3x-4)/(n+x)$ also decrease. The values of $k'=-\dot{\log z}$ on the curve and ray are $6-4q/n\in(0,2)$ and 6. On the curve $\dot{\log D_g}=x/v-(4q/n-1)x/(n+x)>0$ since $(4Q/n_0-1)W<1$; on the ray it is $x/v+x/(n+x)\ge1$. The logarithmic derivative of $D_ge(z)=Cv(n+x)/[x^6(1+Cz)]$ is at most $a/(a-1)-2+2e(z_0)$ and $a/(a-1)-5+6e(z_0)$, respectively, both negative. Thus $D_ge(z)\le D_{g,0}e(z_0)<\beta_*<1/5$. The cap is a strict supersolution; below it $w\le w_*$ and the logarithmic equation has derivative $(1-5w)/(1-\eta)>0$ in $\log\eta$. This proves existence and uniqueness below the cap.

Factor out $(1+D_g\eta s_u)(1+D_g\eta s_v)/(1+D_g\eta^2)$ on each edge. The remainder is $1+D_gY_uY_v$, $Y_u=(s_u-\eta)/(1+D_g\eta s_u)$. The prefactor contributes per site
\[
 O=\log\frac{1+z(1+D_g\eta)^6}{(1+D_g\eta^2)^3}.
\]
Under the new product odds $z(1+D_g\eta)^6$, $Y$ has mean zero by \eqref{smallroot} and values $V_*=(1-\eta)/(1+D_g\eta)$ and $-\eta$. The anchor checks $1-(2+\beta_*)e(z_0)>0$ and $D_{g,0}[(1-e(z_0))/(1+\beta_*)-e(z_0)]^2\ge c_0$ imply $V_*>\eta$ and $D_g(V_*-\eta)^2\ge c_0$. The recursion $Y^2=(V_*-\eta)Y+\eta V_*$ gives $\E Y^l\ge\eta V_*(V_*-\eta)^{l-2}$ for $l\ge2$. In the edge expansion leaves vanish and every remaining term is nonnegative. Each connected leafless component with $s$ vertices and $s+j$ edges contributes at least $w^s c_0^j$; components need only be vertex-disjoint.

Retain components through eight vertices. Their numbers $N_{sj}$ modulo translations only are
\begin{align*}
 N_{4,0}&=3,\quad(N_{6,0},N_{6,1})=(22,18),\quad(N_{7,1},N_{7,2})=(54,8),\\
 (N_{8,0},\ldots,N_{8,4})&=(207,536,180,12,1).
\end{align*}
Write $F_s(w)=\sum_{l\le s,j} lN_{lj}c_0^jw^l$. Insert translates in nondecreasing order of size on a sufficiently large torus. Deleting a specified component bounds its probability by its activity. Each class of size $l$ has $l$ translates through a site; hence a new component meets an old one with probability at most $sF_s$. The partition ratio is one plus its activity times the probability of no conflict. Therefore
\[
 \Delta\ge G:=O+\sum_{s,j}N_{sj}\log[1+c_0^jw^s(1-sF_s(w))].
\]
Since $16F_8(w_*)<1$ and $\partial_{\log w}F_s\le sF_s$, the derivative of $G-O$ in $\log w$ lies between 0 and $F_8(w_*)$.

\lead{Slopes on the two ordered segments}
Let $\alpha_0=(1-5w_*)^{-1}$. Implicit differentiation gives
\[
 \dot{\log\eta}=\frac{-(1-\eta)k'+5w\dot{\log D_g}}{1-5w}\ge-\alpha_0 k'.
\]
The partial logarithmic derivatives of $w$ in $D_g,\eta$ are nonnegative and the latter is at most 1. Thus $\dot{\log w}\ge-\alpha_0 k'$. At the root of \eqref{smallroot}, $O$ is stationary in $\eta$, and
\[
 \partial_{\log z}O=\frac{\eta(1+D_g\eta)}{1+D_g\eta^2},\qquad
 \partial_{\log D_g}O=\frac{3D_g\eta^2}{1+D_g\eta^2}.
\]
Write $E(z)=(1+\beta_*)e(z)+\alpha_0F_8(w_*)$ and $E=.054361923511\ge E(z_0)$. Then $\dot G\ge-k'E(z)$. Also $E(z)-h(z)$ increases on $[0,z_0]$ since $(1+\beta_*)C>(1+Cz_0)^2$.

On the ray we use the second partial derivative as well. Put $a_0=(\beta_*-3/B)/D_{g,0}$. We have $0<a_0<z_0(1-a_0)(1+D_{g,0}a_0)^5$, so $a_0\le\eta_0$. Integration gives $\eta\ge a_0u^{\alpha_0}$, $u=z/z_0$. Thus
\[
 \dot G\ge-6[E(z)-b_*u^{2\alpha_0}],\qquad b_*=\frac{D_{g,0}a_0^2}{2(1+D_{g,0}a_0^2)}.
\]
The check $z_0[(1+\beta_*)C/(1+Cz_0)^2-1]>2\alpha_0 b_*$ makes both the bracket and the bracket minus $h$ increasing in $u$. Their upper bounds are $E-b_*$ and $E-h_0-b_*>0$.

\subsection{Fixing the local coefficients}
Let $[r]_B=\lfloor Br\rfloor/B$, $\delta_0=\min(U_0,G_0)$. The minimum allows either bound to be used along an entire path. Table~\ref{prices} and the corrections in \eqref{score} follow from
\begin{align*}
 f_i&=[\tfrac12\log(ay_0)+\phi_0/4+(\delta_0+s_d(a))/i]_B,\quad d=6-i,\\
 R_*&=[(\delta_0-\log(1+z_0))/6]_B,\qquad Z_*=[M_0(\ell_0/2-2R_*)]_B,\\
 a_i&=[A_{i,0}]_B,\quad t_i^*=[T_{i,0}]_B,\quad L_*=[\lambda_0]_B,\\
 H_*&=[\log(1+z_0)]_B,\quad X_k=[s_{6-k}(a)]_B\quad (1\le k\le5),\\
 P_{i,k}&=\min\{.10,.025k,[s_{d-k}(a)-s_d(a)]_B-k(a_i+a_5)\}\quad (1\le k<d).
\end{align*}
Set $P_{i,0}=0$. A deficient parent must pay the whole $P_{i,k}+k(a_i+a_5)$; a full parent pays $H_*+X_k$. Never add the replaced terms a second time. The joint use of $R_*$ and $Z_*$ is justified below.

\begin{figure}[tbp]
\centering
\includegraphics[width=.96\linewidth]{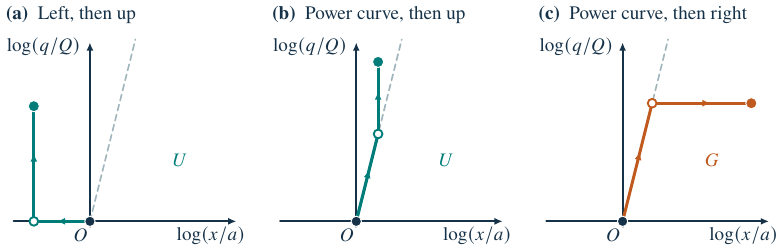}
\caption{Paths in $(\log(x/a),\log(q/Q))$ coordinates, with the same scale on both axes. From the reference point move (a) left then up, (b) along the power curve then up, or (c) along the curve then right. The first two paths use $U$, the last uses $G$. The line is a choice for estimates, not a phase boundary.}\label{fig:paths}
\end{figure}

\subsection{Five directed segments}\label{segments}
As in Fig.~\ref{fig:paths}, for $x\le a$ move left at $Q$ and then raise $q$ at fixed $x$, using $U$. For $x\ge a$ and $q\ge Q(x/a)^4$ move along the power curve to $x$, then raise $q$, using $U$. Otherwise follow the curve to $a(q/Q)^{1/4}$ and move right at fixed $q$, using $G$. In the array below the three paths use columns $(1,2)$, $(3,2)$ and $(4,5)$, respectively. The same power curve occurs twice because the two bounds have different slopes there.
\[
\begin{array}{c|ccccc}
 &1&2&3&4&5\\\hline
 \text{direction}&\text{left}&\text{up}&\text{power}&\text{power}&\text{right}\\
 \text{bound on }\Delta&U&U&U&G&G\\
 \dd s&-\dd\log x&\dd\log q&\dd\log x&\dd\log x&\dd\log x
\end{array}
\]
Dots now mean derivatives in this positive path length $s$. All vector operations below are componentwise. Write
\[
 \mathbf b=(a/(a-1),1,3,3,0),\quad \mathbf p=(0,0,1,1,1),\quad \mathbf q=(0,1,4,4,0).
\]
Here $b_1=a/(a-1)$ is the first entry of $\mathbf b$. We have $0\le-\dot r\le\mathbf b$; on the curve $\dot{\log r}=x/v-4$, and on the right $r$ is frozen. Thus $\dot\phi\ge-L\mathbf b$ and the loss rate of $\lambda$ is at most $L\mathbf b/2$. The derivatives of $\log y$ on left, up, power and right are $-x/(n+x),-t,-(3x-4)/(n+x),x/(n+x)$ respectively. Use the bounds above and $\partial_{\log x}s_d=-d/(x^d-1)$. In \eqref{base} replace $\Delta$ by the chosen lower bound and subtract $\kappa i\log(q/Q)$. The resulting expression starts at least at $if_i$ and has slopes bounded below, with $u_i=3+i/2$, $j_i=1+i/4$, $S_d=d/(a^d-1)$, by
\begin{align*}
 V_i=\big(&d/2-u_iW-j_iLb_1+S_d,\quad 1-u_it_0-j_iL,\\
 &4-d/2-u_i\mathcal Y-3j_iL-S_d,\\
 &i[(1-\mathcal Y)/2-3L/4]-2E-S_d,\quad i/2-6(E-b_*)-S_d\big)-\kappa i\mathbf q .
\end{align*}

\subsection{Short paths}
Put $s_0=.20$ and first consider paths of total length at most $s_0$. Our budget is the gain $V_i$ at one label-0 endpoint. We will bound the loss on each of its $d=6-i$ same-label steps by $B_i$ and cover the last-edge correction separately. The comparison at the end of this subsection is therefore a check for five deficiencies and five columns.
On these paths $x_{\min}=.8a<x<1.25a<4$ and $q<3Q$. First ignore missing target terms. In the three disordered columns $U-\log(1+z)$ does not decrease: use respectively
\begin{align*}
 3-3W-Lb_1&>6n_0/(n_0+x_{\min}^6),\\
 1-3t_0-L&>3Q/x_{\min}^6,\qquad 1-3\mathcal Y-3L>0.
\end{align*}
In the ordered columns use the bounds for $G-\log(1+z)$. Thus $\rho\ge r_c:=R_*-\int R'\,\dd s$ with $R'=(0,0,0,(E-h_0)/3,E-h_0-b_*)$, integrating the column along each segment.

For the two-step term, $b=D_gh=v(n+x)/(x^6+n)$ does not decrease on the left or upward segments: use $6x_{\min}^6/(n_0+x_{\min}^6)>x_{\min}/(x_{\min}-1)+1$ and $x^6>x$. On the curve and right $D_g$ increases and $h$ has logarithmic loss rate at most 2 and 6, respectively. For $s'=\int\mathbf p\,\dd s$, concavity gives $M\ge m_c=M_0\e^{-12s'}$ and $\ell\ge l_c=\ell_0\e^{-6s'}$. For a retained step with $d'=d_T(w)\le5$,
\begin{align*}
 \rho+d'M(\ell/2-2\rho)_+&\ge r_c+d'm_c(l_c/2-2r_c)_+\\
 &\ge r_c+d'Z_*(1-19s')_+.
\end{align*}
First lower $M,\ell$, then use $1-10M_0>0$ to lower $\rho$ in the \emph{whole} expression. In the positive part alone use $r_c\le R_*$. For $19s'<1$, $3\ell_0\le7(\ell_0/2-2R_*)$ gives relative factors at least $1-12s'$ and $1-7s'$; otherwise the second claim is immediate.

For an ordinary step, $g_i=(1+\cdots+x^{d-1})^{-1}$ has logarithmic loss rate at most 4 when $x$ increases. The expression for $A_i$ is increasing in both arguments for $g_i\ge g_1$ and homogeneous of degree two; $1-(1-g_i)^6$ is concave in $g_i$. Applying $\e^{-r}\ge1-r$ to the rounded initial values, the loss per step is bounded by
\[
 B_i=\max\{8\mathbf p a_i,\ R'+(0,0,6,6,10)t_i^*+95\mathbf p Z_*\}.
\]
For a deficient parent the loss in $s_{d-k}-s_d$ is at most $\mathbf p/(a-1)$ by monotonicity of $j/(x^j-1)$ in $j$. Charge it to one outgoing leaf step. For a full parent charge the loss of $\log(1+z)$ to one leaf, and the escape cost per leaf at rate at most $e_*'=\max_{1\le k\le5}(6-k)/[k(a^{6-k}-1)]=1/[5(a-1)]$. Accordingly replace $B_5$ by
\[
 \max\{B_5,\ \mathbf p/(a-1),\ R'+95\mathbf p Z_*+(0,0,2,2,6)z_0+\mathbf p e_*'\}.
\]
Since $C_+\le m/2$, the last-edge loss is covered by $iL\mathbf b/4$ per site. The five-by-five check $V_i-dB_i-iL\mathbf b/4>0$ has minimum rounded down $0.012024855$. This finishes the short paths.

\subsection{Longer paths}
For a path of length at least $s_0$ the first $s_0$ units of growth can pay for almost all of the local corrections outright. Restart at the anchor rather than adding the two estimates. Drop $\lambda C_+$ and $\mathcal L$ except for the escape cost $s_{6-k}$ of full parents with two or more leaves. Such a parent cannot be a target: the free target is deficient and a surface site has at most one strictly interior neighbour. The ideal cost to restore per same-label step is bounded by
\begin{align*}
 A_i^*&=\max\{a_i,R_*+t_i^*+5Z_*\}\quad (i<5),\\
 A_5^*&=\max\{a_5+.025,R_*+H_*+X_1+5Z_*\}.
\end{align*}
Indeed the deficient-parent correction is at most $.025$ per leaf; put $H_*$ on one leaf of a full parent and add $X_1$ for a single leaf. The other steps need only boundary and two-step terms.

Put $V'_i=V_i-\ind_{i=5}\mathbf p e_*'$. For $i=5$ and a left segment of length $l$, convexity gives $1/(x-1)\ge1/(a-1)+la/(a-1)^2$. Set
\[
 b'=\min\{s_0a/[2(a-1)^2],(V'_{5,2}-V'_{5,1})/2\}>0.
\]
If the first $s_0$ consists of length $l$ left then up, its gain over the left rate is at least $b'[l^2/s_0+2(s_0-l)]\ge b's_0$. This includes $l=s_0$. Add $b'$ only to entry $(5,1)$ of $V'$ to get $\widehat V$. All $V'_i$ are positive and the integrated check
\[
 s_0\widehat V_i>dA_i^*+iL_*/2
\]
has minimum certified excess $0.014246584$. On other paths use the minimum encountered column over the first $s_0$. Subsequent length can only help because all entries of $V_i^{\prime}$ are positive. No gain from the short-path estimate was reused.

\subsection{Target terms and conclusion of the physical estimate}
The omitted $s_d$ at a target is covered by $1/p$, because $1-x^{-d}\ge p$. Long paths already restore all ideal steps. On short paths a target affects at most six outgoing and six incoming steps, including steps to exterior full sites. If the first step survives but the second disappears on removal of a full target from $T$, there are at most $6\cdot5$ additional two-step terms. A target is not a leaf but may have leaf neighbours. A nontarget full parent adjacent to a target still has to be nonred and escape to a nonleaf. If the parent itself is a target restore its correction once. Per target the additional cost is at most
\begin{align*}
 &12\max_i\{a_i,R_*+t_i^*+5Z_*\}+30Z_*+\max\{.10,H_*+X_1\}\\
 &\hspace{1cm}=.212496052<\log(5/4)<1/4.
\end{align*}
For the free target $d\ge2$, leaving at least $\log(1+1/x)>\log(5/4)$ after paying $s_d$. For wiring, $\log(1+nt)\ge\log[1+n_0(x_{\min}-1)/(n_0+x_{\min})]>1/2$ and $|R|\ge2$. Thus $\mathcal S$ pays the rest. Replacing $C_+$ by its signed sum only weakens the bound. With $\e^{\phi/2}\le\alpha$, \eqref{before} proves \eqref{pf} and \eqref{pw}.

\section{The Auxiliary Ising Measure}\label{ising}

We now leave the physical model. A surface with $m$ edges can be produced by reversing all spins on one side of it, provided that initially the spins along the surface are positive. We want a reversal to be inexpensive and a long string of positive spins to be reasonably likely. The following choice balances the two requirements. It is the same for every $q$ and every temperature.

On the cubic torus of sufficiently large even side $L$ put $V=L^3$, let $M$ count unoriented disagreeing edges, and write
\[
 F_L(s)=V^{-1}\log\sum_{\sigma\in\{-,+\}^V}\e^{-sM(\sigma)},\qquad
 \delta_L(s)=-F'_L(s)/3,\quad X=87/50,\quad Y=69/40.
\]
Let $\nu$ be this law at $s=\log X$. There is no external field. We first prove
\begin{equation}\label{delta}
 \delta_L(\log X)<\delta:=.1172.
\end{equation}
By symmetry $\delta_L$ is the probability of a disagreement on a specified edge. This single bound on the nearest-neighbour moment will let us control many conditional probabilities. The main estimate needed later is \eqref{pinshape}: it bounds the probability of pinning a set $H$ to $+$ in terms of the directions of the induced edges at each vertex. All parameters in this section are auxiliary.

\subsection{Two bounds on the auxiliary pressure}
The map $z\mapsto14z_1+19z_2+20z_3\pmod L$ is an $L^2$-sheeted graph cover of the cycle with steps $14,19,20$: the six neighbours have distinct images and $20-19=1$. At $Y$, the partition function upstairs is at most the $L^2$-th power of the one downstairs. This is the log-supermodular cover inequality of Ruozzi~\cite[Theorem 4.1]{Ruozzi}. Here is the argument in our setting.

Write $g,f$ for the two weights and $k=L^2$. Sort the binary column over each vertex in decreasing order, giving layers $A_1\supseteq\cdots\supseteq A_k$. Then $g\le\prod_i f(A_i)$: on each matching the number of disagreements is at least the difference in column sums in absolute value. To sum this many-to-one bound, freeze all but one column $u$. Its weight $h(u)$ is log-supermodular and at most $c\prod_{i\le |u|}r_i$, where $c=\prod_i f(A_i,0)$, $r_i=f(A_i,1)/f(A_i,0)$, with the column omitted from $A_i$.

Take any $a$ different words in one layer $|u|=j$. Replace incomparable pairs by their meet and join until they form a chain. The sum of squared sizes increases strictly and the product of $h$ does not decrease. The upper bound on the chain is $c^a\prod_i r_i^{l_i}$, where the $l_i$ are the original column sums of this array of words, rearranged in decreasing order. This is precisely the product of $c\prod_{i:u_i=1}r_i$ on the original words with a common permutation of coordinates. Those words are still distinct in the original layer. Thus the sum of the largest $a$ logarithms of $h$ is bounded by the corresponding sum for the product weight. Subtract $az$ and maximize over $a$, including zero; then integrate against $\e^z\dd z$ to compare sums of the weights. Summing the layers gives $\sum h\le c\prod_i(1+r_i)$.

Marginalization preserves log-supermodularity. Indeed, expanding in one bit, the equal-bit terms compare directly. Both left cross terms $U,V$ are at most the right meet-zero, join-one term $W$, and $UV\le WZ$ with $Z$ the other right cross term. Expand $(W-U)(W-V)\ge0$ to obtain $U+V\le W+Z$. Thus column elimination iterates.

For the base graph keep 20 bits of memory, newest highest. From word $j$ append bit $b$ by passing to $\lfloor j/2\rfloor+b2^{19}$. If bits $6,1,0$ contain $d$ ones, the two weights are $Y^{-d},Y^{-(3-d)}$. Closed memory walks are exactly labelled periodic words. For this transfer matrix $T$ the check gives a positive vector $w$ with $Tw<Rw$, $R=1.052354533724$. Complementation permits the use of $2^{19}$ rows; the inequality extends by symmetry. Each diagonal entry of $T^L$ is at most $R^L$, whence
\begin{equation}\label{pressup}
 F_L(\log Y)\le\log R+20\log(2)/L.
\end{equation}

For a lower bound at $X$ put $t'=1/X$. Iterate $r\mapsto((t'+r)/(1+t'r))^5$ from 0 for 120 steps, rounding down to multiples of $10^{-12}$. With $a=1+t'r$, $b=t'+r$, $d=a+rb$, $H_0=a^6+b^6$, $p=(a,b)^t$ and $w=(-r,1)^t$ we have
\[
 \begin{pmatrix}1&t'\\t'&1\end{pmatrix}=\frac{pp^t+(1-t'^2)ww^t}{d}.
\]
Expand over sets of edges on which the second summand is used. Sum the spins and take out $H_0/d^3$ per vertex. A vertex of selected degree $j$ contributes
\[
 M_j=(1-t'^2)^{j/2}\,[b^{6-j}+(-r)^ja^{6-j}]/H_0.
\]
These numbers are nonnegative since $0<r<1$, $a>b$ and $ra^5\le b^5$; $M_0=1$. Retain only components with minimum degree two fitting in some permutation of a $4\times3\times2$ box of sites. Round $M_j$ down to multiples of $2^{-40}$ for $j\ge2$ by integer square roots, \emph{before} any inclusion--exclusion.

This gives a gas of vertex-disjoint connected edge sets. Sum their weights $w_C$ and their size-weighted weights over translation classes only, obtaining $u_0=\sum w_C$, $v_0=\sum |C|w_C$. The latter is the weight of all placements touching one vertex. Multiply all activities by $h\in[0,1]$. Deleting one occupied component bounds its probability by $hw_C$. The derivative of the log partition function of the gas is the sum of $w_C$ over placements weighted by the probability that no conflicting placement (including itself) occurs. The union bound gives at least $V(u_0-hv_0^2)$. Integrating,
\begin{equation}\label{presslow}
 F_L(\log X)\ge L_0:=\log(H_0/d^3)+u_0-v_0^2/2.
\end{equation}

\subsection{Conditional sums on a ball of radius two}\label{moments}
A local computation can constrain an infinite system without replacing it by an isolated box. Cho et al.~\cite[Sect.~6]{Boot} discuss this 25-site ball in the context of the lattice Ising bootstrap. For related computations with a seven-site core and its surrounding shell in bounds on the Ising critical point, see~\cite[Sect.~7.1]{QiuI} and~\cite[Sect.~6.2]{Hub}. We do not need a bound on that critical point. We sum over the core exactly, then test inequalities for the possible exterior fields. The quantities we need are a curvature bound at a crossing and the costs of prescribing positive spins.

\begin{figure}[tbp]
\centering
\includegraphics[width=.98\linewidth]{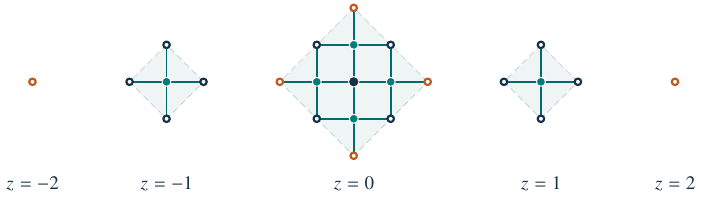}
\caption{The 25 sites used in the conditional sums, drawn in five horizontal layers. The centre is dark, its six neighbours are solid teal, the outer sites are hollow. Vertical edges join coincident positions in consecutive layers. The twelve face-diagonal sites (dark rims) have four neighbours outside the ball; the six axial sites (orange rims) have five.}\label{fig:ball}
\end{figure}

Let $x=\e^s\le X$ be the auxiliary ratio. The ball has one centre, six neighbours (the legs), and an outer layer of 18 sites, as shown in Fig.~\ref{fig:ball}. We use exactly the 36 edges meeting the inner seven sites. For an outer word $\sigma$, sum a spin monomial over the inner signs, giving equal endpoints weight $x$ and unequal endpoints weight 1. Once the centre is fixed the legs are independent: for a leg with $j$ positive neighbours take $x^j-x^{6-j}$ if it occurs in the monomial, and $x^j+x^{6-j}$ otherwise. Include the centre and outer signs in the monomial, then sum over the centre. Write $L_x(S)$ for the result for the product on $S$, summed over the 48 cubic images with multiplicities. Put $o=L_x(\varnothing)$ and $u_*=L_x(\{0,e_1\})$. Sets in products combine by symmetric difference.

Condition now \emph{outside} the ball. There are no edges between outer sites. At one such site with $k$ outside neighbours the ratio of the two field weights lies in $[X^{-k},X^k]$, for $1\le x\le X$. Its field vector is a nonnegative combination of $(87^k,50^k)$ and its reversal. By multilinearity it suffices to check inequalities after applying
\begin{equation}\label{channel}
 (WL)(\eta)=\sum_\sigma L(\sigma)\prod_j(87\ind_{\sigma_j=\eta_j}+50\ind_{\sigma_j\ne\eta_j})^{k_j}.
\end{equation}
Exterior neighbours may be shared: once their spins are fixed, the field weights still factor over the outer layer. For clarity, denote by $\mathcal W_{\rm ext}$ summation against the actual field weights. For a monomial indexed by $S$ we have
\[
 \E_{\rm ext}\left[\frac{\mathcal W_{\rm ext}L_x(S)}{\mathcal W_{\rm ext}o}\right]
 =\frac1{48}\sum_g\left\langle\prod_{v\in gS}\sigma_v\right\rangle
 =\left\langle\prod_{v\in S}\sigma_v\right\rangle .
\]
The first equality conditions on the exterior; the second uses cubic symmetry of the torus law. In each certificate we first sum the \emph{linear inequality} with the true fields, divide by the common positive denominator, and average. Only then do we use translation invariance and reflection positivity. In particular the 102 differences $D_j=L_x(S)-L_x(S')$ of translated pairs or quadruples used in the checks then have expectation zero. Cubic symmetries and global sign reversal reduce even expressions to 3236 outer words.

\subsection{A curvature test only at a crossing}
Write $u=1-2\delta_L(s)$ and $E_e$ for the product on an edge. For $e=(0,e_1)$,
\[
 u'=2F_L''/3,\qquad F_L''=\tfrac34\sum_{e'}(\langle E_e E_{e'}\rangle-u^2).
\]
Each covariance is nonnegative by the second Griffiths inequality~\cite{Griff,KSherman}. We recall a short proof using duplicate spins~\cite{Percus}. For two independent replicas put $a_i=(\sigma_i+\sigma'_i)/2$, $b_i=(\sigma_i-\sigma'_i)/2$. A difference of edge products is $2(a_i b_j+b_i a_j)$. The joint exponential has only nonnegative couplings of $a_i a_j$ and $b_i b_j$. Expand the expectation of two differences: mixed powers at a site vanish and odd powers cancel. The result is twice the covariance.

Retain 163 second edges in positive coordinate directions starting in $[-4,5]^3$ for which the endpoints of both edges fit by translation into the ball. After cancelling repeated signs there are 18 classes $S$ with multiplicities $n_S$. Let $m_0=2.37$, $T_0=10^{12}$ and
\[
 z(x)=1-2\delta-\tfrac{2m_0}3(1-x/X).
\]
The multipliers $\lambda,\mu$ in \file{curve29.json} give, componentwise on $[Y,X]$,
\begin{equation}\label{curve}
 W\left[\tfrac34\sum_S n_S(L_x(S)-z^2o)-m_0o
 -\frac{\lambda(u_*-zo)+\sum_j\mu_jD_j}{T_0}\right]>0.
\end{equation}
At $u=z(x)$, normalization and averaging give $F_L''>m_0$. This is not an unconditional curvature bound. If \eqref{delta} fails, then $u\le z$ at $X$. At every crossing $(u-z)'_s>2m_0(1-x/X)/3\ge0$, so $u\le z$ all the way back to $Y$. With $d=\log(X/Y)$, integration yields
\[
 F_L(\log Y)-F_L(\log X)\ge3\delta d+m_0(d-1+Y/X).
\]
Yet $L_0\ge.047897406661888$, $\log R\le.051030066784005$, and the unrounded rational enclosures give
\[
 (\log R-L_0-m_0(d-1+Y/X))/(3d)\le.117196575186<\delta.
\]
To keep track of the finite torus, the right side must be increased by $20\log 2/(3Ld)$. For $L\ge2^{28}$ this is less than $.0000021$, since $d\ge1-Y/X$ and $\log 2<.7$. Even with this term the bound is strictly below $\delta$, contradicting \eqref{pressup}--\eqref{presslow}. We need the existence of such a torus, not a computation on it.

Here is the interval check in \eqref{curve}. Use $x=1.72+.02t$ on $0\le t\le1$, keeping $W$ fixed. Each microscopic term is a signed power of $x$ of degree at most 36. With $O=Wo_X$, $R_j=\binom{36}{j}(.02/X)^j$ and $e=(2m_0/3)(.02/X)$, the absolute $j$th derivative of a transformed monomial sum divided by $j!$ is at most $OR_j$. Since $|z|\le1$ and $z'_t=e$, the corresponding ninth derivative bound for the left side of \eqref{curve} is $O$ times
\begin{align*}
 E={}&\big[\tfrac32\cdot163+m_0+(2\|\mu\|_1+2|\lambda|)/T_0\big]R_9\\
 &+(\tfrac32\cdot163+|\lambda|/T_0)eR_8+\tfrac34\cdot163e^2R_7.
\end{align*}
Interpolate at $t=j/8$, $0\le j\le8$, using exact rationals. The error formula for degree-eight interpolation multiplies the ninth derivative divided by $9!$ by $\prod_{j=0}^8(t-j/8)$, whose absolute value is at most 1. Every Bernstein coefficient of the interpolant minus $OE$ is positive, with minimum after division by $O$ at least $.001262979$. The Bernstein basis is nonnegative and sums to 1. This proves the assertion on the entire interval, not just at the nodes.

\subsection{Growing a connected positive set}\label{pinning}
Set $A=.0671$, $G=.008268$ and $C=A-G=.058832$. For a set $H$ away from the seam let $c(H),e(H)$ count its induced components and edges. We first show
\begin{equation}\label{pin}
 \nu(\sigma_H\equiv+)\ge2^{-c(H)}\exp[-(A+G)|H|+Ge(H)].
\end{equation}
We use reflection positivity~\cite{FILS} only for planes through sites. For reflection $\theta$ in $x_1=0$, condition on \emph{both} layers $x_1=0,L/2$. The halves are conditionally independent mirror images. Hence $\langle F\theta F\rangle\ge0$ for any real polynomial on the closed half. The polynomials used below have either a basis of single spins or a constant and selected pairs in a half-ball. Their coefficients have denominator $10^7$. Let $R_i$ be the $L_X$ sum for $F_i\theta F_i$.

Given a set of positive pins $P$ and a target $v_0$, let $v$ be the sum of $L_X$ over even subsets of $P\cup\{v_0\}$, and $w$ twice the sum for $P$. Odd moments vanish, so the desired probability is the ratio of the two normalized, averaged quantities. Write $P_j(t)=\sum_{a=0}^j(-t)^a/a!$ and $s_*=1-2\delta$. For each row of Table~\ref{pins} the file \file{p29.json} supplies $\ell,\rho_i\ge0$ and signed $\mu_j$ verifying
\begin{equation}\label{certpin}
 W\left[v-\frac{\ell(u_*-s_*o)+\sum_j\mu_jD_j+\sum_i\rho_iR_i}{T_0}\right]
 >P_{10}(c/B)Ww,\quad Ww>0.
\end{equation}
After normalization, the subtracted terms have nonnegative mean by \eqref{delta}, translation invariance and reflection positivity. Since the even Taylor truncation $P_{10}(c/B)$ bounds $\e^{-c/B}$ from above, the negative log conditional probability is at most $c/B$. There are 53 reflection directions in coefficient space, all using coordinate reflections through sites. Additional positive pins can only help by positive association.

\begin{table}[tb]\centering
\caption{The 63 local pinning tests. A shared corner is a second common neighbour of two old neighbours of the target. Costs in this and subsequent tables are in units of $10^{-9}$.}\label{pins}
\begin{tabular}{@{}lrr@{}}\toprule
Old pins and position of the target&Types&$c$\\\midrule
Third site after the first edge&2&78200000\\
Fourth site, one old neighbour&8&70000000\\
Two old neighbours, one extra nonshared site&5&58832000\\
Fourth site completing a square&1&60000000\\
One old neighbour, four connected pins&39&67100000\\
Two old neighbours, shared corner and one more pin&5&58832000\\
Three different axes: private turn, two shared, straight&3&50564000\\\bottomrule
\end{tabular}\end{table}

We specify the order of growth because a degree bound alone would not justify this list. Delete a nonseparating extremal vertex repeatedly and reverse the order. If there is no cut vertex, use an extremum of $x_1+2x_2+4x_3$. Otherwise minimize $|D|$ over \emph{all} cut vertices $v$ and components $D$ after their removal. No vertex of $D$ is a cut vertex: a component left away from $v$ would contradict minimality. An extremum on $D\cup\{v\}$ can be chosen in $D$, and all its neighbours lie in this set. Thus the old neighbours in the reversed order lie on different axes.

The root costs $\log2$. By \eqref{delta} the second site costs at most $.124656605$. The third has one old neighbour; the fourth has one, or completes a square. Three old neighbours cannot be joined within the three old sites. Excluding the root charge, the cumulative upper costs are below $2A+G,3A+G,4A+G$ or $4A$, respectively. In particular the fourth site completing a square is not charged at the later two-neighbour rate.

From the fifth step on, for one old neighbour grow four connected pins starting there. The target is a leaf of a spanning tree of these five sites, which fits in a radius-two ball about an old vertex. For two old neighbours take a previous neighbour of one of them. If it is shared, extend the connected triple by one old pin. For three old neighbours normalize to $e_1,e_2,e_3$. Each has an old neighbour of the form $2e_i,e_i-e_j$ or $e_i+e_j$. A straight or a private turn suffices; if only the last type occurs, at least two distinct shared sites are necessary. The $5^3$ choices are checked against the templates. The cost for $j$ old neighbours is at most $A+G-Gj$. Each edge is charged once, and different components may be combined by positive association. This proves \eqref{pin}.

\subsection{Keeping the directions of the neighbours}\label{stars}
For $v$ with a neighbour in $H$ write $\tau_H(v)=(d,a)$ for the number of neighbours in $H$ and the number of opposite pairs among their directions. For $H$ without isolated vertices set $\cF(H)=\sum_{v\in H}f(\tau_H(v))$, where
\[
\begin{array}{c|rrrrr}
 (d,a)&(1,0)&(2,0)&(2,1)&(3,0)&(3,1)\\\hline
 Bf&70197100&66235200&67102000&62361500&62502500\\[2pt]
 (d,a)&(4,1)&(4,2)&(5,2)&(6,3)&\\\hline
 Bf&58388700&57935600&53835000&48753400&
\end{array}
\]
Adding one direction to any nonempty star decreases its own $f$ by at least $\gamma_*=.0030949$. We will use the stronger shape-dependent estimate
\begin{equation}\label{pinshape}
 \nu(\sigma_H\equiv+)\ge 2^{-c(H)}\e^{-\cF(H)}.
\end{equation}
The budget here is for a whole set, not a fixed price per added point. Use the preceding order in each component. For prefixes of two to four sites compare their whole star sum with the cumulative charges just given; the check grows every connected set from a fixed first vertex. For a later step put the new vertex at 0, write $P$ for the entire old prefix of its component, $N(v)$ for the six neighbours, and let
\[
 J=P\cap N(0),\qquad E=P\cap\bigcup_{y\in J}N(y).
\]
Each $y\in J$ touches $E$. The exact increment is
\[
 c(J,E)=f(|J|,0)+\sum_{y\in J}[f(\tau_{E\cup\{0\}}(y))-f(\tau_E(y))].
\]
Only the stars at 0 and $J$ change. We compare this increment with the following upper bounds on the conditional cost.

For $J=\{y\}$ and $|E|\le3$ retain \emph{all} of $\{y\}\cup E$, extending to four connected old pins. The added pins cannot change either local star. Indexed by the old degree and the old and new opposite-pair counts at $y$, the stronger targets in \eqref{certpin} are
\[
\begin{array}{c|rrrr}
 (d,a,a')&(1,0,0)&(1,0,1)&(2,0,0)&(2,0,1)\\\hline
 B\,\mathrm{cost}&66160000&67100000&64770000&65880000\\[2pt]
 (d,a,a')&(2,1,1)&(3,0,1)&(3,1,1)&(3,1,2)\\\hline
 B\,\mathrm{cost}&64320000&64400000&63420000&64260000
\end{array}
\]
For $|E|\ge4$ retain just three old legs at $y$ and use $A$. For two old neighbours with only a shared corner in $E$, extend by one pin and use the strengthened cost $.057900$; for other pairs use $C$, and for triples $.050564$.

Where these estimates do not suffice, reduce $J$ to the first $j$ positive axes, enumerate the subsets $E$ meeting every leg, and quotient by the stabilizer of $J$. The counts are
\[
\begin{array}{c|rrrr}
 j&\text{words}&\text{orbits}&\text{needing improvement}&\text{certificates}\\\hline
 1&31&11&3&1\\2&481&164&155&8\\3&3735&682&527&20.
\end{array}
\]
For each of the 685 remaining orbits the check finds a rotated subset $E'\subseteq E$ and a certificate in \file{packpins.json} with lower probability $p/B>P_{10}(c(J,E))$. In the denominator sum the weights for which $J\cup E'$ is all positive or all negative; in the numerator also require agreement of the centre. After averaging, spin reversal gives exactly the desired ratio. Subtract the moment, translation and reflection terms as in \eqref{certpin}, now at scale $10^{18}$, and check strict positivity after $W$. The minimum probability surplus in the subset comparison is at least $1727/B$. Pins are dropped only for probability estimates, never in $c(J,E)$. Telescoping proves \eqref{pinshape}.

\section{Recovering Many Interfaces from One Configuration}\label{coding}

There are two possible sources of overcounting. With a \emph{pattern fixed}, we construct many inputs for the same event and must show that the inputs are distinct. With an \emph{output fixed}, we must show that the groups of edges used by a pattern determine it uniquely. The first assertion concerns the probability of one event; the second lets us sum over events.

There are also two kinds of randomness. The experiment draws only spins and update coins. The independent selections in \sect{product} serve only to sum probabilities. They are not part of the experiment.

\subsection{The experiment and its output}
Encode the geometric labels by $s(0)=+$ and $s(1)=-$. Draw $\eta\sim\nu$ and independent uniform variables $U_x$ on $[0,1]$. At a site of sign $s(a)$ with $N$ neighbours of opposite sign reverse the spin if $U_x<r_a(N)$, where
\begin{align*}
 r_a(N)&=u_a\ind_{N\ge4}+(t_a-u_a)\ind_{N\ge5},\\
 (t_0,u_0)&=(.318,.0615),\qquad (t_1,u_1)=(.035,0).
\end{align*}
Use the original input at every site, making just one simultaneous update. Denote the output by $\zeta$ and its law by $\mu$. No geometric labels, pins or paths are supplied to this experiment.

\begin{figure}[tbp]
\centering
\includegraphics[width=.97\linewidth]{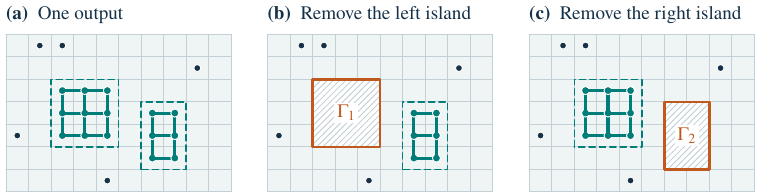}
\caption{Why delete just one component? In a schematic wired pattern the two chosen islands have negative boundary sites. (a) Other negative components may also occur. (b) After removing the left component, the right one is part of the connected exterior. (c) Repeating the operation for the right component recovers its own cut. Neither the signs of the exterior away from a cut nor the connectivity of its positive sites are prescribed.}\label{fig:groups}
\end{figure}

For each connected component $A_-$ of the negative sites of $\zeta$, delete \emph{only that component} from the underlying torus graph. For each remaining connected component $B'$ take the nonempty set $E(A_-,B')$ as one group. Other negative spins may belong to $B'$ (Fig.~\ref{fig:groups}). Each disagreeing edge is in exactly one group. For a pattern of \sect{critical} let $\cE$ be the event that each $\Gamma_j$ occurs as a whole group.

\subsection{A forest for the negative endpoints}
Fix a pattern. Leave a constant-label collar at least three sites wide near the seam of a sufficiently large even torus. Any finite list of placements admits such a common torus; exterior paths can be rerouted in the collar. From now on $d$ denotes deficiency (the index $i$ in Table~\ref{prices}), not same-label degree. Write $c(x)$ for the geometric label, $F_a$ for the endpoints of label $a$, and $F=F_0\cup F_1$. At $x\in F_a$ let $d_x$ count cut edges, $\ell_x$ same-label neighbours in $F$, and $n_x=6-d_x-\ell_x$. Set $c_x=0$ if the latter $\ell_x$ directions include an opposite pair, and $c_x=2^{-\ell_x}$ otherwise. Let $\widehat C_1=\sum_{x\in F_1}c_x$.

\lead{Why a forest is needed}
Making the two ends of every cut edge have the correct signs is not enough. Several distinct negative components could then touch the same cut. We will connect its negative endpoints by paths, prescribing nothing in the bulk beyond what those paths need.

Start with nearest-neighbour edges in $F_1$. On a square with just two adjacent cut edges sharing a label-0 endpoint, join their label-1 endpoints by a candidate edge with the remaining corner as its label. For a component of this enlarged graph mark all cut edges whose label-1 endpoints belong to it. Each square has an even number of marks: opposite crossings have adjacent label-1 ends, adjacent crossings have identical or joined ends, and in a checkerboard each label-1 end contributes two. Extend to the whole lattice, not around a torus cycle. Count marks modulo two along a path from a fixed exterior site. The count is independent of the path: commuting coordinate steps changes it by the sum around a square, and deleting a backtrack changes it by zero. This potential is constant on the common complement and on each finite side, since no edge within one side is marked. Its jump is therefore the same across every edge of a given $\Gamma_j$. Thus every $\Gamma_j$ is entirely marked or unmarked. In particular its label-1 endpoints are connected in the enlarged graph.

The uncoloured graph on $F$ already has at most $k$ components, since each candidate can go through the shared label-0 endpoint there. Each contains a whole cut and at least four sites. But such a route cannot be used inside a negative component. Contract the nearest-neighbour components of $F_1$. Their number is at most $\widehat C_1$: for each choice of signs of the three axes each component has a minimum of the signed coordinate sum, and the fraction of choices for which a vertex has no backward neighbour is precisely $c_x$. A candidate joining distinct contracted vertices has its label $z$ outside $F$, or the two endpoints would already be connected through $z$.

\begin{figure}[tbp]
\centering
\includegraphics[width=.98\linewidth]{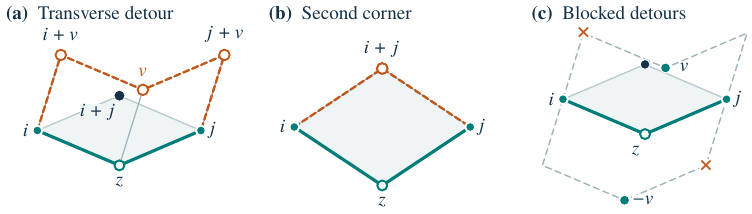}
\caption{Two ways of joining the negative endpoints $i,j$. Teal solid edges pass through the full site $z$. (a) The opposite corner is of label 0, but a detour (dashed) can leave the square along the third axis. (b) A label-1 opposite corner gives a second two-step route. (c) Failure of both transverse detours makes both $v$ and $-v$ endpoint directions. One must still test connectivity through the other directions.}\label{fig:routes}
\end{figure}

\lead{When a second route exists}
At any full site $z$ of label 1 put $S_z=\{i:z+i\in F_1,\ |i|_1=1\}$, $\ell_z=|S_z|$, and translate $z$ to 0. On these at most six directions examine perpendicular pairs $i,j$, writing $c=i+j$. All routes may use the direct path through 0. Make the following additional connections (Fig.~\ref{fig:routes}).
\begin{itemize}
\item If $c$ has label 0 and for some direction $v$ along the remaining axis $i+v,j+v$ both have label 1, add a soft edge. Its alternate path has interior $P=\{i+v,v,j+v\}$. Fix one choice of $v$.
\item If $c$ has label 1, use a pre-existing path if $c\in F_1$; otherwise add a soft edge with $P=\{c\}$.
\end{itemize}
Take the transitive closure. Set $\operatorname{hard}(z)=1$ if some original candidate ($c$ of label 0) still has disconnected ends, and 0 otherwise. This test requires only the second layer: for the second rule the local pair is joined either way.

A hard site has $\ell_z\ge5$. Indeed choose a candidate still disconnected after closure. Its detours on both sides fail, so both transverse directions $v,-v$ belong to $S_z$: each touches an opposite label. If $\ell_z=4$, the sites $-i,-j$ are full. Then $i,v$ are connected by their common corner or a detour using $-j$, since $i-j,v-j$ have label 1. Likewise $v,j$ are connected using $-i$, a contradiction.

In the global contracted graph add all soft edges and retain as hard edges the candidates whose ends are still separated by the local test. Every removed candidate already has a path using soft edges and original nearest-neighbour connections. Only now take a spanning forest, so every required pair remains connected. Write $\mathcal A$ for the selected soft edges and $T$ for the \emph{distinct} labels of selected hard edges. The choices are made before sampling. Since a label may serve several edges,
\[
 |\mathcal A|+|T|\le\widehat C_1.
\]
Put $H=F\cup T$. Each new site touches $F$, so $c(H)\le k$; here $c(H)$ counts components, whereas $c(x)$ denotes a site label. Apply \eqref{pinshape} to the final $H$, then compare star sums. All original stars in $F$ are nonempty. Each new leg lowers its old star cost by at least $\gamma_*$, even at a site shared by several labels. With $b=.553885114>\log X$,
\begin{equation}\label{initial}
 X^{-m}\nu(\sigma_H=+)\ge2^{-k}\exp\left[-bm-\cF(F)-\sum_{z\in T}\{f(\tau_F(z))-\gamma_*\ell_z\}\right].
\end{equation}
In this comparison a new site is charged its star in $F$; additional neighbours in $T$ only lower the charge. This compares the two final potentials. It does not prescribe a growth order in \sect{pinning}.

Write $\Pr_H,\E_H$ for conditioning the original $\nu$ on $\sigma_H=+$. A neighbour outside $H$ has negative probability at most $q_-=.065$. Indeed grow four connected pins within $H$ from the contact site. They include at most two neighbours of the target: a pair must be at distance two in the four-site graph, and three would require a common corner other than the target. Hence the 39 or five four-pin templates of Table~\ref{pins} apply. Use $\e^{-A}>.935$. A single isolated pin would not suffice.

\subsection{Counting inputs without multiplicity}\label{sources}
A source is a site where we deliberately put in a wrong sign and ask the random update to correct it. We do not change the experiment. We simply count more of its successful inputs.
Start with $\sigma_H=+$ and set $\eta_x^0=s(c(x))\sigma_x$. The weight ratio is $X^{-m}$: exactly the genuine cut edges change agreement, and all previously agreed. The possible sources $Y$ are endpoints of types $(c,d)=(0,1),(1,1),(1,2)$. Flip any $I\subseteq Y$ to obtain $\eta^I$, forbidding simultaneous selections only for adjacent sites of the same label. The map $(\sigma,I)\mapsto\eta^I$ is injective for the fixed pattern. Indeed $Y\subseteq H$, so
\[
 I=\{y\in Y:\eta_y^I\ne s(c(y))\},\qquad
 \sigma_x=s(c(x))(-1)^{\ind_{x\in I}}\eta_x^I .
\]
This inverse reads the \emph{input}, not the output. Distinct inputs can and should lead to the same output event.

At an endpoint let $N_-$ count original negative spins among its $n$ full neighbours of the same label. Write $i_x,j_x$ for selected neighbours of the same and opposite labels, respectively. At a selected source of label $a$ put $a'=t_{1-a}/X^4$, $b'=u_{1-a}/X^2$; here $a'\ge b'$. Without adjacent selections a source of deficiency one has weight penalties $X^{-4},X^{-2}$ and repair rates $t_{1-a},u_{1-a}$ when $N_-=0,1$. For deficiency two keep only $N_-=0$. Use the increasing lower bound
\[
 \varphi_x=\begin{cases}
 (a'-b')\ind_{N_-=0}+b'\ind_{N_-\le1},&d=1,\\
 b'\ind_{N_-=0},&d=2.
 \end{cases}
\]
In particular no association inequality is applied to the event of exactly one negative spin.

\begin{figure}[tbp]
\centering
\includegraphics[width=.98\linewidth]{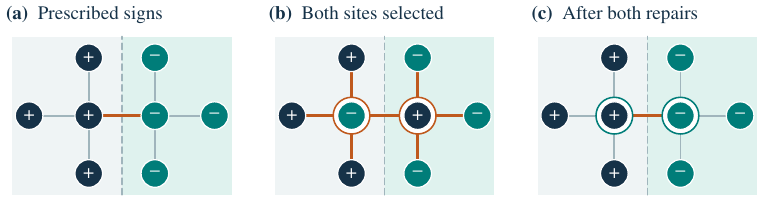}
\caption{The common edge in a simultaneous repair. A planar section shows a cut (dotted) with one cut edge at each of the two central sites. Orange bonds disagree. Assume the unseen neighbours agree with the prescribed signs in (a). In (b) both central signs are reversed, so their common edge still disagrees. A single flip would add four disagreements in three dimensions; flipping both adds ten, not eight. Panel (c) shows the event that both sites are repaired and the other displayed sites are unchanged.}\label{fig:repair}
\end{figure}

On a cut edge with both ends selected (Fig.~\ref{fig:repair}), the two single flips each claimed one fewer disagreement, but together change none. The correction is $X^{-2}$. A selected opposite neighbour increases the trigger count at a selected source by one. At a selected deficiency-two source with $N_-=0$ this raises the repair rate from $u_0$ to $t_0$ for either one or two hits. Since $t_0/u_0\ge(3X^2/4)^2$, a valid factor per selected pair is
\begin{equation}\label{pairs}
 \lambda_{yz}=\begin{cases}0&c(y)=c(z),\\ X^{-2}&c(y)\ne c(z),\ d_y=d_z=1,\\ 3/4&\text{otherwise}.
 \end{cases}
\end{equation}
To see the accounting, assign the gain from each doubly selected cut edge incident to a deficiency-two source to that source. The other end has label 0 and deficiency one, so no such edge is assigned twice. For a nonzero source term with one or two hits the gain is at least $(3X^2/4)^{j_y}$, cancelling the $X^{-2}$ penalties down to $3/4$ per edge. More explicitly, for legal $I$ the source factor after integrating the repair coins is
\[
 X^{-2m_\times(I)}\prod_{y\in I}X^{-(6-2d_y-2N_-(y))}r_{1-c(y)}(6-d_y-N_-(y)+j_y),
\]
where $m_\times$ counts doubly selected cut edges. This dominates $\prod_{y\in I}\varphi_y\prod_{yz\in E(I)}\lambda_{yz}$, without counting the rate increase twice.

For an unselected endpoint the probability of not being changed incorrectly is exactly
\[
 Q_x=1-r_{c(x)}(d_x+N_-(x)+i_x-j_x).
\]
For a selected endpoint multiply by this same number as a further lower bound: the repair coin is \emph{not} read again. For fixed $I$ these are increasing functions of the original spins.

\subsection{Local probability bounds for the update}\label{localprob}
For given $d,\ell$ denote lower bounds for $\Pr_H(N_-=0)$ by $P_d(\ell)$, and for $\Pr_H(N_-\le1)$ at $d=1$ by $P_{\le1}(\ell)$. In order starting at $\ell=0$ the integers after multiplying by $B$ are
\begin{align*}
 BP_1:&\quad749997840,794155184,840304007,888987372,939904005,B,\\
 BP_2:&\quad809301182,851090386,894984638,946317596,B,\\
 BP_{\le1}:&\quad967307736,979449281,988915386,996028202,B,B.
\end{align*}
Replacing the indicators in $\varphi_y$ by these bounds yields $g_y=g_{a d\ell}\le\E_H\varphi_y$ (zero off $Y$).

Here is the derivation of the checks. Put the source at 0. Write $C$ for the cut directions and $S$ initially for the same-label endpoint directions. When testing legs successively, include in $S$ the legs already found positive. In addition to $0,C,S$ retain pins at
\[
 E=\{u+v:u\notin C,\ v\in C,\ u\ne-v\},
\]
where $u,v$ are unit directions. Each face diagonal touches two opposite labels, hence belongs to $F$, even if $u$ is itself an endpoint. Drop other pins by positive association. For the all-positive probability let $f$ now denote the untested directions. Use the recursion
\[
 D(C,S)=\max\{Q_{\rm block}(C,S),\max_{z\in f}p(C,S,z)D(C,S\cup\{z\})\},
\]
with terminal value 1. Here $Q_{\rm block}$ tests all remaining legs at once, and $p$ is the better of the single-leg bounds with and without diagonal pins. This is the chain rule, not independence. Minimize over geometries only after choosing the order.

For a fixed outer word sum the 36-edge weights over both centre signs and all cubic images, requiring agreement with the centre at $C,S,E$. For a single-leg numerator require agreement also at that leg, for a block require it everywhere, and for the last row exclude two or more disagreements in $f$. Spin reversal gives the intended ratios after averaging. The bare-star version uses the even-moment expansion. Apply \eqref{certpin} with the stated rational lower probability instead of the Taylor bound. The four files for bare stars, steps, blocks and at most one disagreement contain respectively $11,36,24,9$ types, with multiplier scales $10^{12},10^{15},10^{15},10^{15}$. The verification enumerates 960 directed steps.

For protecting endpoints, use \emph{upper} bounds $M_k$ on $\Pr_H(d+N_-\ge k)$ separately for $k=4,5$ (Table~\ref{tails}). With $U$ the full same-label directions retain
\[
 K=\{0\}\cup C\cup S\cup\{u+v:u\in U,\ v\in C,\ u\ne-v\}
\]
with $S$ at its initial value. Removing other pins enlarges the decreasing tail. For a nontrivial entry let $W_0$ be the sum with $K$ agreeing with the centre, $V_0$ the part with at least $k-d$ disagreements in $U$. The witness in \file{dual.json} checks
\[
 W[10^{15}(M_kW_0-V_0)-\lambda(u_*-s_*o)-\textstyle\sum_i\mu_iD_i]>0,
\]
with $\lambda\ge0$, using common normalization. Average before using the moment inequalities as in \sect{moments}. Take the worst orientation. We never subtract two upper bounds to estimate exactly four disagreements.

\begin{table}[tb]\centering
\caption{Upper tails before introducing the selected set. Entries are $BM_k$; for $\ell\ge3$ both tails vanish. Dashes denote impossible types.}\label{tails}
\begin{tabular}{crrrrrr}\toprule
 &\multicolumn{2}{c}{$\ell=0$}&\multicolumn{2}{c}{$\ell=1$}&\multicolumn{2}{c}{$\ell=2$}\\
 $d$&$k=4$&$k=5$&$k=4$&$k=5$&$k=4$&$k=5$\\\midrule
 1&2834635&259035&1218055&63178&407149&0\\
 2&17547472&914620&9587164&286718&3570383&0\\
 3&139545683&8299002&94640129&2808651&48160302&0\\
 4&$B$&84942999&$B$&43212059&$B$&0\\
 5&$B$&$B$&$B$&$B$&--&--\\\bottomrule
\end{tabular}\end{table}

\subsection{Two uses of association, in different spaces}\label{product}
For a shift $h$ let $S_x(h)=1-u_a m_4-(t_a-u_a)m_5$ at an endpoint of label $a$. For $k=4,5$ write $r=k-d-h$. If $r\le0$ set $m_k=1$, if $r>n$ set $m_k=0$. Otherwise use $M_k$ at $h=0$ and $\min(1,nq_-/r)$ at $h\ne0$ by Markov's inequality. In the latter case take the minimum also with $1-P_1(\ell)$ at $d=1,r=1$, with $1-P_{\le1}(\ell)$ at $d=1,r\ge2$, and with $1-P_2(\ell)$ at $d=2$. Thus $\E_H Q_x\ge S_x(i_x-j_x)$.

\lead{A decreasing bound for protection}
A hit across the cut helps an unselected site. Move part of this gain into the weight of the source. Define $R_{ad}=1$ for $d<4$ and
\[
 R_{a5}=\frac{1-u_a-q_-(t_a-u_a)}{1-t_a},\quad
 R_{a4}=\max\left(1,\frac{1-q_-(t_a+u_a)}{1-u_a}\right).
\]
Here $1\le R_{a4}\le R_{a5}$. Put $R_x=R_{c(x),d_x}$ and
\begin{align*}
 \alpha_y&=g_y\prod_{x\sim y:\ c(x)\ne c(y)}R_x,\qquad \pi_y=\alpha_y/(1+\alpha_y),\\
 W_x(i,j)&=\begin{cases}
 \min_{0\le v\le i,\ 0\le z\le j}S_x(v-z)R_x^{-z},&d\ge4,\\
 \min_{0\le v\le i}S_x(v),&d<4.
 \end{cases}
\end{align*}
The remainder is nonincreasing in selections and $R_x^{j_x}W_x(i_x,j_x)\le\E_H Q_x$: use $v=i_x,z=j_x$ for $d\ge4$, and discard helpful hits otherwise. This precludes taking several incompatible gains at the same site.

\lead{First association: fixed choices, random spins}
At any full label-1 path site define on the \emph{entire} spin space
\begin{align*}
 M_x(I)&=|N(x)\cap I|+\sum_{y\in N(x)\setminus I}\ind_{\sigma_y=-},\\
 A_x(I)&=\{\sigma_x=+,\ U_x\ge t_1\ind_{M_x(I)\ge5}\}.
\end{align*}
Given $\sigma_H=+$ this suffices for correct negative output there. For each hard label require $A_z(I)$, and for a soft edge require the single event
\begin{equation}\label{fork}
 A_z(I)\ \cup\ \bigcap_{x\in P\setminus F} A_x(I).
\end{equation}
An empty intersection is certain. Path sites in $F$ are already handled by repair or protection. Let $C_I$ be the intersection of all these requirements. For each individual requirement let $G_a(I)$ denote the decreasing lower bound for its probability derived in \sect{detours}.

For fixed $I$ all these events are increasing in $\sigma$ and in the remaining uniform variables. So are $\varphi_y$ and $Q_x$. Under the pinned Ising law times the independent uniforms off $F$, the FKG inequality~\cite{FKG} applies even to intersecting paths. The uniforms enter only through finitely many thresholds, so they can be replaced by finite ordered variables. Correct endpoints and the resulting paths imply $\cE$ as proved below. Using input injectivity and integrating the endpoint coins gives
\begin{align*}
 \frac{\mu(\cE)}{X^{-m}\nu(\sigma_H=+)}
 &\ge\sum_{I\ \mathrm{legal}}\prod_{yz\in E(I)}\lambda_{yz}\,
 \E_{H,U_{F^c}}\left[\ind_{C_I}\prod_{y\in I}\varphi_y\prod_{x\in F}Q_x\right]\\
 &\ge\sum_{I\ \mathrm{legal}}\prod_{yz\in E(I)}\lambda_{yz}
 \prod_{y\in I}g_y\prod_{x\in F}R_x^{j_x}W_x(i_x,j_x)\prod_{a\in\mathcal A\sqcup T}G_a(I).
\end{align*}
In the second line the requirements making up $C_I$ were separated by association. We have not conditioned on a successful repair or on a random choice of $I$.

\lead{Second association: independent choices}
Now use $\prod_x R_x^{j_x}=\prod_{y\in I}\prod_{x\sim y:c(x)\ne c(y)}R_x$. Illegal subsets have zero pair factor. Factor out $\prod_{y\in Y}(1+\alpha_y)$; the remaining sum is the following expectation under \emph{independent} selections with probabilities $\pi_y$:
\[
 \E_\pi\left[\prod_{yz\in E(Y)}(1-(1-\lambda_{yz})\ind_{y,z\in I})
 \prod_{x\in F}W_x(i_x,j_x)\prod_{a\in\mathcal A\sqcup T}G_a(I)\right].
\]
All factors are nonnegative and decreasing on all subsets. By Harris's inequality~\cite{Harris} the expectation is at least the product of their expectations. This is an inequality for a product measure. Conditioning on legality would destroy the independence we need; instead a forbidden pair contributes a zero factor inside the expectation.

Set $A_{ad}=R_{1-a,5}^d\max_\ell g_{ad\ell}$ and $p_{ad}=A_{ad}/(1+A_{ad})$, zero for nonsources. To define $V_x\le\E_\pi W_x$, replace each neighbouring $\pi_y$ by its upper bound $p_{c(y),d_y}$ and take the expectation of $W_x$ with those independent bits. For example with $h,j$ same-label neighbours of deficiencies one and two the first argument has law $\mathrm{Bin}(h,p_{a1})+\mathrm{Bin}(j,p_{a2})$ with independent terms. Use the analogous independent opposite-label count for $d\ge4$. The logarithm is taken after averaging.

For source types $(0,1),(1,1),(1,2)$ respectively put $\rho=.00545,.0300,.0165$ and write
\begin{equation}\label{halves}
 B_y=\log(1+\alpha_y)+\tfrac12\sum_{z\sim y,\ z\in Y}
 \log(1-(1-\lambda_{yz})\pi_y^2\rho_z/\rho_y),
\end{equation}
zero off $Y$. The arguments are positive since $\pi_y<.045$ and $\rho_z/\rho_y<6$. The two half-edge terms sum to at most $\log(1-(1-\lambda_{yz})\pi_y\pi_z)$ by $\sqrt{(1-a)(1-b)}\le1-\sqrt{ab}$. Formula \eqref{halves} needs the type of the neighbour, not its selection probability. This saves one layer in the final enumeration. In particular, if the individual path requirements have lower bounds $G_a$ as above, we have proved
\begin{equation}\label{masterproduct}
 \frac{\mu(\cE)}{X^{-m}\nu(\sigma_H=+)}
 \ge \exp\!\left(\sum_{x\in F}(B_x+\log V_x)\right)
 \prod_{a\in\mathcal A\sqcup T}\E_\pi G_a .
\end{equation}

\subsection{The price of two routes}\label{detours}
Equation~\eqref{masterproduct} lets us price just one route at a time, even when routes overlap. Fix $I$ and consider one soft edge. Reduce the positive pins from $H$ to $K=\{i,j,i+j\}$ in the transverse case and $K=\{i,j\}$ in the same-label corner case. This reduction is applied to the \emph{whole increasing union} in \eqref{fork} using the extension $A_x$ just defined, not to a branch with a negative centre. Put $p_0=\Pr_K(\sigma_0=+)$ and $p_2=\Pr_K(\sigma_0=-,\sigma_P=+)$. The bounds used are
\[
 \begin{array}{l|rrrr}
 &D_0\le p_0&S_0\le p_0+p_2&Q_-&r=|P|\\\hline
 \text{transverse}&.942451&.9830470&.065&3\\
 \text{same-label corner}&.939657&.9934058&.068&1
 \end{array}
\]
To verify the first two columns, expand the all-positive indicator on $U$ as $2^{-|U|}\prod_{u\in U}(1+\sigma_u)$. For the union add the terms for $K\cup\{0\}$ and $K\cup P$ and subtract their intersection. Average with the globally reversed image and clear denominators by 128. The inequalities in \file{fork.json} are of form \eqref{certpin} at scale $10^{15}$ with the same factor 128 on the moment terms.

In this paragraph let $j_x=|N(x)\cap I|$ for a full site. Given also a positive centre the direct route has two pinned legs; each other leg has negative probability at most $Q_-$. In the first case this follows from four connected pins, in the second from a fourth site with one old neighbour and cost $.070$. Indeed $\e^{-t}\ge P_{13}(t)$ at both costs, with $P_{13}$ as in \sect{pinning}. For $l$ certainly positive legs put
\begin{align*}
 m_{l,Q_-}(j)&=\begin{cases}1&j\ge5,\\0&6-l+j<5,\\
 \min(1,(6-l)Q_-/(5-j))&\text{otherwise},\end{cases}\\
 U_{l,Q_-}(j)&=-\log(1-t_1 m_{l,Q_-}(j)).
\end{align*}
Errors are bounded by $j$ plus the number of negative remaining legs. By Markov's inequality the direct route contributes at least $p_0 S_z$, $S_z=\exp[-U_{2,Q_-}(j_z)]$. For a hard label in $H$ at least five legs are pinned; use just four and set $G_z(I)=\exp[-U_{4,.065}(j_z)]$.

For the alternate route retain the disjoint event that the centre is negative and all of $P$ positive, including $P\cap F$ but without rereading any coins on $F$. Each interior full site has two positive neighbours along the path. With no selected neighbour it cannot be changed since $u_1=0$. Otherwise require $U_x\ge t_1$. Put $b'=\sum_{x\in P\setminus F}\ind_{j_x>0}$ and $w=(1-t_1)^{b'}$. The resulting lower bound is
\begin{align*}
 p_0S_z+p_2w&\ge S_z[(1-w)p_0+w(p_0+p_2)]\\
 &\ge S_z[D_0+(S_0-D_0)w]\ge S_z S_0 w^{1-D_0/S_0}=:G_e(I).
\end{align*}
The last step is weighted arithmetic--geometric mean. We did not infer a lower bound for $p_2$ by subtracting lower bounds. Both $G_e$ and $G_z$ decrease with selections.

Let $p_*=\max(p_{11},p_{12})\le.044791302$, $N\sim\mathrm{Bin}(6,p_*)$. All neighbours of a full path site have label 1. Thus $j_x$ is dominated by $N$ and $\E_\pi b'\le r[1-(1-p_*)^6]$. Jensen's inequality yields
\begin{align*}
 -\log\E_\pi G_e\le{}&-\log S_0+\E U_{2,Q_-}(N)\\
 &+(1-D_0/S_0)r[1-(1-p_*)^6][-\log(1-t_1)].
\end{align*}
For a hard label the analogous bound is $\E U_{4,.065}(N)$. The three upper costs in units $1/B$ are $18729940,7676342,3856$, using unrounded $p_*$. Use $L_b=.018730000$ for either soft edge and $H_b=.000004000$ for a hard label.

\subsection{The total cost and the output map}
By \eqref{masterproduct} the route factors cost at most $L_b|\mathcal A|+H_b|T|$. Since $|\mathcal A|+|T|\le\widehat C_1$, this is at most $L_b\widehat C_1+(H_b-L_b)|T|$. Combine the last term with the pinning cost of the \emph{same} site in \eqref{initial} before taking a positive part. We can now sum over all locally hard sites, without knowing which ones the forest used. This gives
\begin{equation}\label{jcost}
\begin{split}
 J={}&bm+\cF(F)+L_b\widehat C_1-\sum_{x\in F}(B_x+\log V_x)\\
 &+\sum_{\substack{z\notin F:\ c(z)=1\\ \operatorname{hard}(z)=1}}
 [f(\tau_F(z))-\gamma_*\ell_z+H_b-L_b]_+ .
\end{split}
\end{equation}
The last correction is $19634500/B$ or $11458000/B$ for $\ell_z=5,6$.

It remains to verify the deterministic implication used in the input count. Suppose that all endpoints have their prescribed output and the selected forest routes connect their ends in negative components. Negative paths cannot cross a true cut. For each $j$ its label-1 endpoints are all in one negative component $A_j$. Delete only $A_j$.

If label 1 is the finite side, $A_j\subseteq S_j$ and every inner endpoint is deleted. The connected complement $S_j^c$ stays intact and has no edge to $S_j\setminus A_j$. Hence it is a whole remaining component and $E(A_j,S_j^c)=\Gamma_j$. If label 1 is the common side, $S_j$ stays intact and all its outside neighbours are deleted, so $E(A_j,S_j)=\Gamma_j$ is again a group. In particular the argument for one wired hole does not require any of the other holes to have a positive interior. This proves $\mu(\cE)\ge2^{-k}\e^{-J}$.

Finally fix the output. Map each recovered unordered family to the subset of its $k$ groups. Each such group determines its finite side by taking the indicator zero far away and integrating its boundary modulo two in the common lattice chart. Equivalently, the difference modulo two of two candidate indicators is constant and vanishes at infinity. Only actual hits must be integrable, not arbitrary winding groups. The map is injective and uses no input, coins or choice of forest. This proves part 2 of Proposition~\ref{three}.

\section{Comparing the Costs on the Whole Lattice}\label{matching}

The physical estimate and the counting estimate are now sums of local terms. Comparing them separately at each vertex would fail: a corner can be expensive to describe even when its neighbours are inexpensive. A related redistribution along a path was used in~\cite[Sect.~3.4]{QiuI}. Here we redistribute the difference over edges and face diagonals of the lattice. A separate inequality uses the fact that none of our components is very small.

\subsection{Putting the two costs at the same sites}
For a label-0 endpoint of deficiency $i$ subtract $m_i^*=\min(Ba_i,Bt_i^*)$ units from each same-label step and add $\lfloor(6-i)m_i^*/i\rfloor$ units to each cut edge. Here one unit is $1/B$. This loses less than $i$ units per endpoint. The resulting columns are
\[
\begin{array}{c|rrr}
 i&B\wt f_i&B\wt a_i&B\wt h_i\\\hline
 1&625298553&0&1722870\\
 2&608388643&0&2034487\\
 3&609057706&0&2731009\\
 4&623965691&0&3213745\\
 5&674733601&4367125&1500673
\end{array}
\]
Substitute these columns in \eqref{score} to obtain $\wt D\le D$. Do not change $C(u)$: the subtraction at a full parent still uses the original $t_j^*$.

At a centre $x$ form a local difference $b_x$ as follows. Here $d$ is the deficiency and $\ell$ counts same-label endpoint neighbours only.
\begin{itemize}
\item At every label-0 centre add $C(x)$, and if $d>0$ add $\ell\wt a_d+(6-d-\ell)\wt h_d$.
\item At a label-1 endpoint add $\wt f_{d_y}-b-\eps$ for each opposite neighbour $y$, and $L_*c_{\rm end}(x)-L_b c_x$. The first of these last two terms is signed. At a full label-1 centre subtract the hard-site correction of \eqref{jcost} if applicable.
\item At every endpoint add $B_x+\log V_x-f(\tau_F(x))$. In the star count \emph{all} neighbouring endpoints, including the opposite ones.
\end{itemize}
Thus $\sum_x b_x=\wt D-J-\eps m$. No term from a distant constant region contributes.

\lead{A flat piece of interface}
Consider the two half-spaces separated by a coordinate plane between lattice layers. We compute costs per crossing edge, before redistribution. Both endpoints have $(d,\ell)=(1,4)$ and star $(5,2)$. On side 0 the full site one layer back has one endpoint neighbour, hence contributes $5Z_*$. On side 1 we have $c_{\rm end}=1/2$, $c_x=0$ and no hard site. Thus the physical cost per edge is
\[
 \wt f_1+4\wt a_1+\wt h_1+5Z_*+L_*/2\ \ge\ .627643238.
\]
The lower bounds for $B_x+\log V_x$ in units of $1/B$ are $3\,532\,912$ and $31\,059\,882$ on the two sides, respectively. The counting cost per edge is therefore at most
\[
 b+2f(5,2)-(3\,532\,912+31\,059\,882)/B=.626962320.
\]
The difference exceeds $\eps$ even without transfers. This calculation only tests a flat patch. At a corner the costs need not balance at the same vertex.

\subsection{Two transfers that cancel}
\begin{figure}[tbp]
\centering
\includegraphics[width=.96\linewidth]{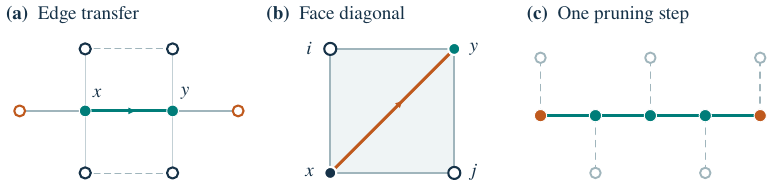}
\caption{Three local comparisons. (a) In one plane of the edge stencil, reversal exchanges the two axial extensions and the two sites in each transverse pair. The other transverse axis contributes two more pairs. (b) Reversing a face diagonal preserves its two intermediate corners. (c) Original leaves (open circles) are removed simultaneously. The two new leaves of the remaining path are not original leaves. Only the first two comparisons cancel by reversal.}\label{fig:transfer}
\end{figure}

Figure~\ref{fig:transfer} illustrates the two transfers and the pruning step below. The integer data in \file{full19.json} specify signed outflows in units of $1/B$. For a directed edge record the initial label $s$, the disagreement bit $c$, and ten bits indicating agreement with the initial site. Bits 0 and 1 are the backward and forward axial extensions. Next come four transverse pairs, each consisting of a transverse neighbour and its translate along the edge, with opposite directions consecutive. On reversal swap the members of each pair, including the axial pair, and complement all ten bits if $c=1$. Sort the transverse pairs within each transverse axis and then sort the two axes. Denote this form by $a$ and the form for the reversed edge by $a'$.

For $c=1$ use the word oriented from label 0, with positive sign from that end. For $c=0$ use the smaller of $a,a'$ with the initial label, sign positive if $a<a'$ and negative if $a>a'$; tied forms have zero transfer. Enumerate the nonzero keys by first occurrence in increasing $(s,c,\text{word})$ order before canonicalization. This gives 414 indices into the edge list. The check verifies reversal for all $2\cdot2\cdot2^{10}$ inputs.

For a directed face diagonal with opposite labels at the ends, require that both intermediate corners have the same label $c$. Sort their deficiencies $i,j$. A row $[c,i,j,v]$ of the diagonal list gives outflow $(2s-1)v$; missing entries and other cases are zero. These outflows also cancel, since reversal leaves the intermediate sites unchanged. Write $t_x$ for the sum of both kinds of outflow from $x$, in real units.

\subsection{An inequality after removing leaves}
In each monochromatic component simultaneously remove the original leaves, just once. Write $H_i$ for the number of same-label neighbours of deficiency $i$. At a nonleaf the remaining degree is $r=6-d-H_5$. The remainder is connected. It cannot be a singleton, which would give at most seven original vertices. Two remaining leaves cannot be adjacent: otherwise there were just two adjacent centres surrounded by original leaves, with at most two axial extensions and one leaf in each of the four transverse directions (two in the same direction would be adjacent). This gives at most eight sites.

For label 1 only, add to the difference the term
\begin{equation}\label{prune}
 a_x=.009706873\left[\ind_{3\le d\le4,\ r=1}H_4
 -\ind_{d=4,\ r\ge2}\min(H_3+H_4,r-1)\right].
\end{equation}
Else put $a_x=0$. Its sum is nonpositive. Each positive unit points from a remaining leaf to a nonleaf of deficiency four, which must have $r=2$ and no original leaf neighbours. It cannot receive from both sides: the remaining component would have just three sites with at most two original leaves at either end, at most seven in all. Thus the negative term covers all receipts. Original leaves ($d=5$) must not be counted as remaining leaves even if the formula for $r$ returns 1.

\Needspace{12\baselineskip}
\subsection{Finite verification and conclusion}\label{finalcheck}
Consider a ball of radius two about $x$.

\begin{lemma}[Local comparison]\label{localcomparison}
Suppose that $x$ and each of its six neighbours have a same-label neighbour, and that at least one same-label neighbour of $x$ is not a leaf. Then $b_x+a_x-t_x\ge0$. On a nonconstant ball the lower bound is $1793/B$ for label 0 at $x$ and $1796/B$ for label 1.
\end{lemma}
\begin{proof}
The two layers determine all seven deficiencies, the central star, the hard-site test and both transfers. In \eqref{halves} and in the bound $V_x$ we need a neighbour's type but not its list of endpoint neighbours. This is why no third layer is needed.

Keep the absolute label at the centre and express all other labels by agreement with it. Sort the three counts of same-label neighbours along the axes. Excluding a centre with no same-label neighbour leaves nine first-layer types up to the 48 cubic symmetries. For each type enumerate all $2^{18}$ outer words. A matching neighbour has deficiency equal to the number of zero bits among its other five neighbours. A mismatching one has deficiency one plus the number of one bits there. Reject an isolated neighbour or a centre whose same-label neighbours are all leaves. Keep full centres: they are needed for the connectivity test of \sect{coding}.

The verification rounds $B(b_x+a_x-t_x)$ downwards term by term. For the logarithms in \sect{product} round $(x-1)/(x+1)$ down to a multiple $z$ of $10^{-18}$, check $|z|<1/4$, and use the lower bound
\[
 2\left(\sum_{j=1,3,\ldots,25}\frac{z^j}{j}-\frac{|z|^{27}}{27(1-z^2)}\right).
\]
This follows from the increasing inverse hyperbolic tangent and a geometric tail bound. Half-edge terms are divided by two rounding down again. Costs are rounded upwards and signed gains towards minus infinity. The large rational products use arbitrary-precision integers. The array stage uses signed 64-bit integers; its scaled products including rounding are bounded by $8B^2+8B<2^{63}$, and the additions involve only bounded multiples of the unit-scale coefficients.

Before the two neighbour tests there are $2\cdot9\cdot2^{18}=4\,718\,592$ rows. Of the $4\,333\,246$ retained rows, the two constant ones give zero. The minima on the others are 1793 and 1796 units for central labels 0 and 1, respectively. The hard test holds for $92\,159$ outer words at a full label-1 centre. The alternative enumeration in Appendix~\ref{app:checks} starts from all $2^{25}$ absolute labellings, retains $30\,067\,070$, and yields the same list of lower bounds after symmetry reduction and reordering.
\end{proof}

Every ball in a pattern satisfies the hypotheses of Lemma~\ref{localcomparison}: an isolated vertex or a centre surrounded on its own side only by leaves would give a component of at most seven sites. Since the transfers cancel and \eqref{prune} has nonpositive sum,
\[
 D-J-\eps m\ \ge\ \sum_x b_x\ \ge\ \sum_x(b_x+a_x-t_x)\ \ge\ 0.
\]
All terms vanish on constant neighbourhoods, so the sums are finite. This proves part 3 of Proposition~\ref{three} and completes the proof of Theorem~\ref{mainthm}.\hfill$\square$\par

\appendix
\section{A Restriction on a Scalar Comparison}\label{app:barrier}

We isolate a difference between the preceding argument and the use of a single cut-counting constant. This appendix is not used in the proof of Theorem~\ref{mainthm}. We use the letters $Q,x,s$ locally.

\begin{prop}
For $3\le Q\le24$, $x>1$ and $0<s<1$ put $u=1+(x-1)/Q$, $y=x/u$. The following two inequalities cannot hold simultaneously:
\begin{equation}\label{scalar}
 s^2xu\ge H(s):=[(1+s)(1+s+s^2)]^{1/3},\qquad y^3<Q(1-s^3).
\end{equation}
\end{prop}
These are relaxed necessary conditions for the parameter choice in \cite[Proposition 7.1]{PeiC}. Retain just $k=0$ in (5), giving $\e^t\ge H(s)$, weaken $s^2x\ge\e^t$ in (6) to $s^2xu\ge\e^t$, and discard the other restrictions, including the constraint on $x$ from the counting constant. The observation concerns this system of inequalities only.

\begin{proof}
Let $A=(1-s^3)^{1/3}$, $v=((1-s)/(1+s))^{1/6}$ and $B'=sv$. Since $u=(Q-1)/(Q-y)$ and $x=yu$, we get $Q-y\le (Q-1)s\sqrt{y/H(s)}$. Insert $y<Q^{1/3}A$ and use $\sqrt{A/H(s)}=v$ to obtain
\[
 Q^{2/3}<F_Q(s):=A+(Q-1)Q^{-1/6}B'.
\]
The derivative of $F_Q(s)/Q^{2/3}$ in $Q$ has the sign of $B'(Q+5)Q^{-1/6}-4A$. As $(Q+5)Q^{-1/6}$ increases for $Q>1$, the maximum is at $3$ or 24.

Now $A''=-2s/(1-s^3)^{5/3}$ and $(B')''=v(s-6)/(9(1-s^2)^2)$ are negative. The tangent at $r$ is therefore an upper bound. With $a=A(r)$, $c=(Q-1)Q^{-1/6}v(r)$ its endpoint values are
\[
 T(0)=a^{-2}+\frac{cr^2}{3(1-r^2)},\quad
 T(1)=(1-r^2)a^{-2}+c\left(1-\frac r{3(1+r)}\right).
\]
The following rationals satisfy $a_0^3<1-r^3$, $c_0^6>(Q-1)^6(1-r)/(Q(1+r))$. Replacing $a,c$ by $a_0,c_0$ gives upper bounds strictly below $M$ at both ends.
\[
\begin{array}{r|rrrrr}
 Q&r&a_0&c_0&M&M^3\\\hline
 3&.7&.869&1.25&1.76&5.451776\\
 24&.8266&.7578&9.1467&8.319&575.722725759
\end{array}
\]
Since $M^3<Q^2$ in both cases we have a contradiction.
\end{proof}
At $Q=25$, $s=.827$, $y=2.21$ and $x=24y/(25-y)$ satisfy \eqref{scalar}. This does not imply that the unrelaxed comparison works there.

\section{Reproducing the Finite Inequalities}\label{app:checks}

All terminating decimals used as bounds are rationals. The ancillary directory contains the verification programs and the integer data, rather than a solver or a search history. From that directory run Python 3.9 or later with NumPy installed and assertions enabled:
\begin{verbatim}
(cd theorem19 && python3 -Bu check.py && python3 -BSu jump_extra.py)
python3 -BSu barrier.py
python3 -BSu examples.py
\end{verbatim}
The two programs on the first line serve different purposes. The first checks the finite inputs to Proposition~\ref{three}, including the margins in Lemma~\ref{localcomparison}. It also prints a weaker truncation estimate. For the bounds in Theorem~\ref{mainthm} use the \texttt{EXCESS} and \texttt{1/p} lines of the second program, which evaluates \eqref{density} and the estimate following Lemma~\ref{join}. The last two lines check the tangents in Appendix~\ref{app:barrier}, the box example and the prefactor in \eqref{arm}. No network access is needed.

To check the argument in stages, the index in \texttt{README.txt} maps each section to a program and to line numbers in \texttt{theorem19/check.txt}. The two uses of a 25-site ball are different. In \sect{ising} its outer spins parametrize conditional sums, and inequalities are averaged in the auxiliary measure. In \sect{matching} the bits are geometric labels. Lemma~\ref{localcomparison} must hold pointwise, with no averaging. The two neighbour tests there are necessary conditions; a row is not discarded merely because its extension to a whole interface is unclear.

\lead{Physical pressure}
In \file{core.py} the past-window computation processes edges while retaining the open partition of the active vertices. Introduce a singleton at the first encounter. A closed edge has factor 1, an open edge factor $v_0$ and merges its endpoints. Forget a nonterminal after its last incident edge, multiplying by $Q$ for every disappearing component. Retain the three predecessors until the end. Propagate both mass and mass times open-edge count, adding the old mass to the moment before multiplying on an open branch. The terminal five partitions are checked against all eight choices for the three new edges. This computes $\gamma,j_*,U_*$ with common denominators.

For the ordered expansion grow connected sets from their lexicographic minimum at 0, adding unused adjacent vertices greater than 0 and removing duplicates. A spanning tree gives such a growth order. There are $162\,913$ sets of size eight. Enumerate subsets of their induced edges (and of the smaller sets), keeping connected graphs of minimum degree two. Enclose the small root between consecutive multiples of $10^{-24}$. Within its cap $w$ increases with $\eta$ and the numerator and denominator inside the logarithm defining $O$ increase separately.

For a physical logarithm invert if necessary and extract powers of 2, reducing to $1\le u\le2$. Round $(u-1)/(u+1)$ down to a multiple of $10^{-34}$ and use the odd series through degree 63. The error per series is at most $2(1/3)^{65}/[65(1-1/9)]+3\cdot10^{-34}<10^{-29}$. Include the errors for the multiples of $\log2$ and round outwards to $10^{-25}$. The routines in \file{pressure.py}, \file{treeprice.py} and \file{frozen.py} reconstruct the anchor bounds, derivatives, path and target allowances and corrections, comparing the row for 19 with \file{treeprice.json}.

\lead{Auxiliary pressure and conditional sums}
In \file{aux.py} floating point proposes a positive vector for the transfer matrix; the acceptance inequality is integer. In the component enumeration a frontier edge carries a connectivity label through processed vertices. Choose the forward edges at the next vertex, merging incident labels and disallowing degree one. If a component disappears, accept it only with empty frontier and stop; this counts a single connected component. A translation class of spans $s_i$ has $\prod_i(b_i-s_i+1)_+$ placements in a box of sides $b_i$. A first difference in each side therefore counts every fitting class once. Apply inclusion--exclusion over permutations of $(4,3,2)$, retaining multiplicities when equal boxes are combined. A box with fewer than two nontrivial axes contributes nothing.

The transform \eqref{channel} splits into Hamming convolutions on 12 and six bits. For distance-$j$ sum operators on $n$ bits use $jB_j=B_1B_{j-1}-(n-j+2)B_{j-2}$, checking exact division. For a rational $x=p/q$ clear $q^{36}$, restoring it before interpolation. The files \file{curve29.json} and \file{p29.json} contain the crossing and 63 pinning witnesses, not physical thresholds. The further tests in \file{pins19.py} use the 44 strengthened four-pin inequalities, 29 star witnesses and six route tests, including two unused checks. The local source and protection tests use \file{source.py}, \file{weights.py}, \file{joint.py} and \file{check4.py}. The selected-set averages and final comparisons are in \file{gas19.py} and \file{check.py}.

\lead{Additional implementations}
The optional programs in \file{replay19} include a scan of all $2^{25}$ absolute colourings before symmetry reduction, separate outer-word sums, and a reconstruction of the physical bounds accepting the ten small-graph counts as inputs. They share definitions and some data or routines with the main verification. The row digest and expected outputs are given in the accompanying logs. These calculations verify finite inequalities; they do not check the analytic arguments, the two injections, or the passage to infinite volume.

\section{A Direct Proof of the White-Noise Limit}\label{app:white}

We give the short argument for Corollary~\ref{white} under the exponential bound \eqref{arm}. The point is to exclude a random limiting variance. Conditional on the bonds, the colours of distinct clusters are independent, but the sizes and locations of the clusters are not.

Write $\phi=\phi^0_{p_c,q}$ and $\chi=\sum_h\phi(0\conn h)$. The free bond law is mixing under translations. The proof is the free-boundary counterpart of the wired tail argument in \sect{critical}. Indeed, for an increasing cylinder event $A$ supported strictly inside a box $\Lambda$ and an event $D$ on finitely many edges outside, domain monotonicity gives
\[
 \phi(A\cap D)\ge\phi^0_{\Lambda,p_c,q}(A)\,\phi(D).
\]
This follows first in finite boxes and then by passage to the free limit. Apply the same inequality to $D^c$. The absolute covariance is at most $\phi(A)-\phi^0_{\Lambda,p_c,q}(A)$, which tends to zero as $\Lambda$ grows. Inclusion--exclusion and approximation by cylinders extend mixing to bounded observables.

\lead{Conditional variance}
Take a smooth compactly supported test $g:\R^3\to\R^{q-1}$ and write $g_x=g(x/n)$. The corresponding scalar projection of the field is $\sum_C a_C\cdot S_C$, where $S_C$ is the colour vector of cluster $C$ and
\[
 a_C=(n^3\chi_n)^{-1/2}\sum_{x\in C}g_x.
\]
Only clusters meeting $K_n=\{x:g_x\ne0\}$ matter. The conditional variance is $V_n/(q-1)$, where
\[
 V_n=\sum_C|a_C|^2
 =\frac1{\chi_n}\sum_{h\in\Z^3}\frac1{n^3}\sum_x
 (g_x\cdot g_{x+h})\ind_{\{x\conn x+h\}}.
\]
For fixed $h$ the inner average converges in $L^2$ to $\phi(0\conn h)\int |g|^2$. Its mean converges by Riemann sums. In its variance the pairs at bounded separation contribute $O(n^{-3})$ for each fixed cutoff, and the remaining covariances are uniformly small as the cutoff tends to infinity, by mixing. The expected absolute value of the inner average is at most $C_g\phi(0\conn h)$, summable by \eqref{arm}. Thus $V_n\to\int |g|^2$ in $L^1$.

\lead{Gaussian limit and moments}
No cluster carries a macroscopic coefficient. Indeed $|a_C|\le\|g\|_\infty |C|n^{-3/2}$. A union bound over the $O(n^3)$ sites of $K_n$ and the third moment of $|C(0)|$ give $\phi(\max_C |a_C|>\eta)=O_{g,\eta}(n^{-3/2})$ for each $\eta>0$. At each fixed frequency $t$, expanding the conditional characteristic functions gives the product limit
\[
 \E\left[\exp\!\left(\mathrm i t\sum_C a_C\cdot S_C\right)\,\middle|\,\omega\right]
 \ \longrightarrow\ \exp\!\left(-\frac{t^2}{2(q-1)}\int |g|^2\right)
\]
in probability: the error in the logarithm is $O_t(V_n\max_C|a_C|)$ when the maximum is small. Boundedness gives unconditional convergence. Varying $g$ gives all finite-dimensional limits.

For an even moment of order $2r$, expand conditionally. A cluster index appearing just once contributes zero. Grouping the remaining terms by their multiplicities and using $\sum_C|a_C|^j\le V_n^{j/2}$ for $j\ge2$ bounds that moment by $C_r V_n^r$. Since
\[
 V_n\le \|g\|_\infty^2 n^{-3}\sum_{x\in K_n}|C(x)|,
\]
all moments of $V_n$ are uniformly bounded by Jensen's inequality and \eqref{arm}. Uniform integrability and polarization now give convergence of every joint test moment.

Finally multiply the field by a smooth cutoff supported inside a fixed cube and regard the result as periodic on that cube. The preceding second-moment bound is uniform in the Fourier mode, since it uses only the support and supremum norm. Summing with weights $(1+|k|^2)^{-s}$ gives a uniform expected squared $H^{-s}$ norm for every $s>3/2$. Compact embedding into $H^{-t}$ for $t>s$ gives tightness there. Exhaustion by cubes gives local tightness, and the test-function limits identify the law. This proves Corollary~\ref{white}.

\section*{Data and code availability}
The verification programs, rational witnesses and reproduction instructions accompany this preprint as ancillary files. No simulation data are used.

\section*{Use of AI tools}
OpenAI Codex was used in exploring the argument, developing and checking proof steps, writing and testing verification code, and preparing the text and diagrams. The finite checks are specified separately from the analytic arguments to allow both to be examined directly.

\end{document}